\documentclass[11pt,a4paper]{article}
\usepackage[T1]{fontenc}
\usepackage{lmodern,amsmath,amssymb,amsthm,booktabs,array}
\usepackage[margin=1in]{geometry}
\usepackage{hyperref}
\usepackage{xurl}
\usepackage{mathrsfs,amsbsy,bm,enumerate,xcolor,comment,mathtools,microtype}
\definecolor{DangerousAxiomBlue}{RGB}{46,56,255}
\definecolor{DarkAxiomBlue}{RGB}{107,131,255}
\definecolor{AxiomBlue}{RGB}{153,187,255}
\definecolor{SafetyAxiomBlue}{RGB}{194,214,255}
\definecolor{DarkBlue}{RGB}{0,0,230}

\hypersetup{
  pdftitle={Many-Particle Collision Reduction and Integrability of Multispecies Long-Range Swap Models},
  pdfauthor={Colin Defant, Eunghyun Lee, Haobo Ma, Wenlin Zhang},
  pdfsubject={Coordinate Bethe ansatz, first-return kernels, and collision reduction},
  pdfkeywords={multispecies exclusion process, long-range swap, coordinate Bethe ansatz, killed Markov chain, exact spectrum},
  colorlinks=true, allcolors=black}

\usepackage[skip=\baselineskip,indent=0pt]{parskip}
\AtBeginEnvironment{abstract}{}
\AtBeginEnvironment{thebibliography}{\clearpage\setlength{\parskip}{3pt}}
\usepackage[noadjust]{cite}
\usepackage{caption}

\usepackage{tikz}
\usetikzlibrary{arrows.meta,calc}
\colorlet{swapblue}{DangerousAxiomBlue!68!black}
\colorlet{swappale}{SafetyAxiomBlue!56!white}
\definecolor{swaprust}{RGB}{156,66,28}
\definecolor{swapink}{RGB}{42,51,70}
\tikzset{
  swap arrow/.style={-{Stealth[length=5.5pt,width=4.4pt]},line width=.75pt,
                      draw=swapink,line cap=round,line join=round},
  swap site/.style={circle,minimum size=18pt,inner sep=0pt,line width=.65pt,
                    draw=swapink,fill=white,text=swapink},
  swap accent/.style={draw=swapblue,fill=swappale,text=swapblue},
  swap weight/.style={font=\small,text=swapink,inner sep=2pt}
}
\usepackage[noabbrev,capitalise,nameinlink]{cleveref}
\crefname{conjecture}{Conjecture}{Conjectures}
\crefname{lemma}{Lemma}{Lemmas}
\crefname{proposition}{Proposition}{Propositions}
\crefname{example}{Example}{Examples}
\crefname{definition}{Definition}{Definitions}
\crefname{remark}{Remark}{Remarks}
\crefname{corollary}{Corollary}{Corollaries}

\newtheorem{theorem}{Theorem}[section]
\newtheorem{proposition}[theorem]{Proposition}
\newtheorem{corollary}[theorem]{Corollary}

\newtheorem{lemma}[theorem]{Lemma}

\theoremstyle{definition}
\newtheorem{definition}[theorem]{Definition}
\theoremstyle{remark}
\newtheorem{remark}[theorem]{Remark}
\theoremstyle{definition}
\newtheorem{example}[theorem]{Example}

\newcommand{\realR}{\mathbb R}
\newcommand{\Id}{\mathbf I}
\newcommand{\B}{\mathbf B}
\newcommand{\Bp}{\mathbf B'}
\newcommand{\A}{\mathbf A}
\newcommand{\X}{\mathbf X}
\newcommand{\D}{\mathbf D}
\newcommand{\Pmat}{\mathbf P}
\newcommand{\T}{\mathbf T}
\newcommand{\one}{\mathbf 1}
\newcommand{\EE}{\mathbb E}
\newcommand{\PP}{\mathbb P}
\newcommand{\Om}{\Omega}
\newcommand{\pL}{\pi_{\mathrm L}}
\newcommand{\pR}{\pi_{\mathrm R}}
\newcommand{\norminf}[1]{\left\lVert #1\right\rVert_\infty}
\DeclareMathOperator{\diag}{diag}

\newcommand{\dfn}[1]{\textcolor{black}{\emph{#1}}}

\title{Many-Particle Collision Reduction and Integrability of Multispecies Long-Range Swap Models}
\author{Colin Defant$^{1}$ \quad Eunghyun Lee$^{2}$ \quad Haobo Ma$^{3}$ \quad Wenlin Zhang$^{3,4}$\\[5pt]
\small $^{1}$Axiom Math, 124 University Avenue, Palo Alto, CA 94301, USA\\
\small $^{2}$Nazarbayev University, Kazakhstan\\
\small $^{3}$ChronoAI Pte Ltd, Singapore\\
\small $^{4}$National University of Singapore, Singapore\\[3pt]
\small\texttt{colin@axiommath.ai} \quad \texttt{eunghyun.lee@nu.edu.kz} \quad \texttt{e1327962@u.nus.edu}}
\date{}

\begin{document}
\maketitle

\begin{abstract}
We prove that the multispecies long-range swap model is integrable via the coordinate Bethe ansatz for all values of its interpolation parameters. In this model, which was introduced by the second author, each species $a$ has a parameter $\mu_a\in[0,1]$ that determines what happens when two particles of species $a$ encounter each other. For rightward encounters, $\mu_a=0$ gives blocking and $\mu_a=1$ gives pushing. The roles of the endpoints are reversed for leftward encounters. Previous work established the necessary scattering relations and reduced the problem to showing that a certain many-particle collision system always has a unique solution. A crucial tool in our analysis is an auxiliary killed Markov chain on species words with a marker. This allows us to interpret the return operators arising from the collision recursion as first-return kernels. We then compute the spectra of these operators, including algebraic multiplicities. For a block of $k+2$ letters (with $k\geq1$), the first-return kernel $\X_k$ has spectral radius at most $k/(2(k+1))<1/2$, and the maximum absolute row sum of $(\Id-\X_k)^{-1}$ is at most $2$. Both bounds hold for every composition and are sharp over the class of models, even for fixed $k$.
\end{abstract}

{\small\noindent\textit{2020 Mathematics Subject Classification.} Primary 60K35. Secondary 82C22, 60J10, 15B48, 15A09.\par
\par}

\section{Introduction}\label{sec:intro}

\subsection{Exclusion Processes and Their Multispecies Variants}

An \dfn{exclusion process} is a model in which particles move on a lattice subject to the rule that no site can contain more than one particle \cite{Liggett1985}. For example, in the \dfn{totally asymmetric simple exclusion process (TASEP)}, a particle attempts to move one step to the right and sits still if the destination is occupied. On the other hand, in a \dfn{drop--push process}, a particle that collides with a block of particles can push through the block. These are two familiar examples of dynamics that can be studied using the coordinate Bethe ansatz \cite{Ali,Schutz-1997}. In 2001, Sch\"utz \cite{Schutz-2001} gave a broader overview of exactly solvable stochastic particle systems.

Introducing several species of particles changes the picture because the outcome of a collision may depend on the species involved. In 2010, Chatterjee and Sch\"utz \cite{Chatterjee-Schutz-2010} studied transition probabilities for the TASEP with first-class and second-class particles using the Bethe ansatz. For the multispecies asymmetric simple exclusion process (mASEP), coordinate Bethe ansatz formulas were developed by Tracy and Widom \cite{Tracy-Widom-2013} and by the second author \cite{Lee-2020}. Multispecies drop--push models and partially asymmetric reaction--diffusion models were studied in \cite{Roshani-Khorrami-2003,Alimohammadi-Naimi-2005} through boundary conditions and Bethe ansatz solvability constraints.

The second author studied multispecies dynamics with long-range jumps in \cite{Lee-2024} and introduced the \dfn{multispecies long-range swap model} in \cite{Lee2026}. This model uses a priority order on the species, and an empty site is considered weaker than every particle. A particle that attempts to jump bypasses each stronger particle that it meets and exchanges positions with a weaker one. In this way, repeated local interactions can produce a long-range exchange. Each event is initiated by an attempted nearest-neighbor jump, but the resulting rule is not the same as the one in the usual mASEP.

Let us now discuss encounters between two particles of the same species $a$. Here, the active particle and the resident are indistinguishable, so it is reasonable to let the active particle either stop (by exchanging with the resident) or continue past the resident. The model in \cite{LeeJSTAT2026} allows both. In a rightward encounter, the active particle continues with probability $\mu_a$ and exchanges with probability $1-\mu_a$, and these two probabilities are swapped in a leftward encounter. Here, $\mu_a\in[0,1]$ is a parameter attached to the species $a$. Note that $\mu_a$ affects the interaction mechanism rather than the clocks; this is in contrast with the integrable TASEP models with particle-dependent hopping rates considered by R\'akos and Sch\"utz \cite{Rakos-Schutz-2006}.

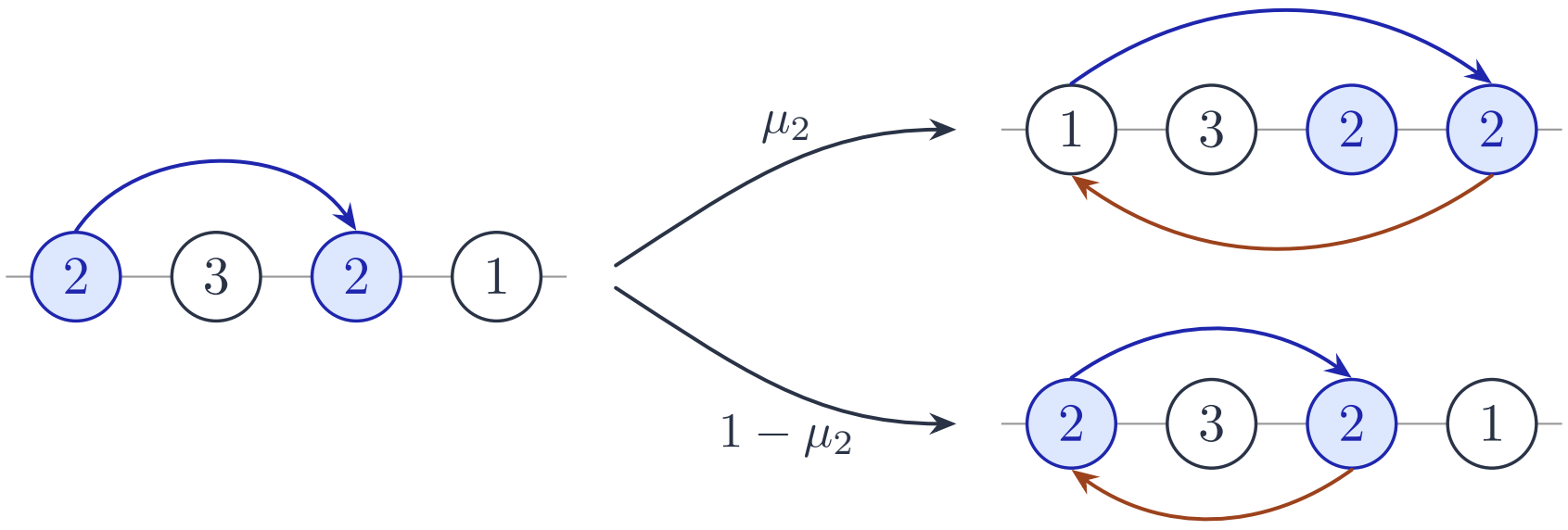
\begin{figure}[htbp]
\centering
\begin{tikzpicture}[x=1cm,y=1cm]
  % Each row shows the same four sites. The arcs trace the net displacements.
  \foreach \row/\dx/\dy/\word in {
      A/0/0/{2,3,2,1},B/7.1/1.05/{1,3,2,2},C/7.1/-1.05/{2,3,2,1}}{
    \begin{scope}[shift={(\dx,\dy)}]
      \draw[black!40] (-.5,0)--(3.5,0);
      \foreach \s [count=\i from 0] in \word {
        \ifnum\s=2
          \node[swap site,swap accent] (\row\i) at (\i,0) {$\s$};
        \else
          \node[swap site] (\row\i) at (\i,0) {$\s$};
        \fi
      }
    \end{scope}
  }
  \draw[swap arrow,swapblue] (A0.north) to[out=56,in=124] (A2.north);
  \draw[swap arrow] (3.85,.08) to[out=33,in=180]
       node[swap weight,above=2pt,pos=.53] {$\mu_2$} (6.28,1.05);
  \draw[swap arrow] (3.85,-.08) to[out=-33,in=180]
       node[swap weight,below=3pt,pos=.53] {$1-\mu_2$} (6.28,-1.05);
  \foreach \row/\last in {B/3,C/2}{
    \draw[swap arrow,swapblue] (\row0.north) to[out=36,in=144] (\row\last.north);
    \draw[swap arrow,swaprust] (\row\last.south) to[out=-144,in=-36] (\row0.south);
  }
\end{tikzpicture}
\caption{The leftmost $2$ passes the $3$ and encounters the other $2$.
If it passes again, it swaps with the $1$ (top). If it exchanges with the
other $2$, the word is unchanged (bottom). The arcs on the right show
the net displacements of the two particles that trade places.}
\label{fig:encounter}
\par\smallskip
\begin{minipage}{.94\linewidth}\small
Here $\mu_2$ is the probability of a \emph{rightward} pass. In the auxiliary chain, $(3,1322)$ denotes the word $1322$ with a marker between the last two letters. The marker steps \emph{left} with the same probability $\mu_2$. \Cref{ex:physical-exit} traces the full path and recovers the rate $p\mu_2$ of $2321\to1322$, where $p$ is the rightward jump rate.
\end{minipage}
\end{figure}

\Cref{fig:encounter} illustrates both outcomes of a rightward encounter. We label the species so that larger labels correspond to stronger particles.

Does exact solvability survive once we allow $0<\mu_a<1$? If $\mu_a\in\{0,1\}$ for every $a$, then all same-species encounters are deterministic. But if some $\mu_a$ lies strictly between $0$ and $1$, then a single collision in a packed block can lead to arbitrarily many repeated local resolutions, and we have to show that summing over all of them produces a unique answer. Doing this is the main task of the present article.

\subsection{Integrability}\label{subsec:meaning}

The word \emph{integrability} has several meanings in the literature on interacting particle systems. In this article, we always mean integrability by the coordinate Bethe ansatz, in the same sense as \cite{Lee2026,LeeJSTAT2026}. We now briefly recall what this means.

Physical configurations satisfy $x_1<\cdots<x_n$, but the coordinate Bethe ansatz works with a free evolution equation in which the coordinates range independently over $\mathbb Z$. A two-particle boundary relation encoding the interaction is used to remove the terms of the free equation that fall outside the physical region. One then makes an ansatz in which the solution is a superposition of plane waves indexed by permutations of the spectral parameters and in which the coefficients of two permutations differing by an adjacent transposition are related by a two-particle scattering matrix.

In order for this construction to define the dynamics of the model, two consistency requirements must be satisfied.
\begin{enumerate}[(R1)]
\item \emph{Many-particle reduction.} Consider the free equation at an admissible tuple. Given the admissible values, repeated use of the two-particle boundary relation must uniquely determine all the non-admissible values that arise.
\item \emph{Scattering consistency.} Two sequences of adjacent transpositions that lead to the same permutation must assign the same Bethe amplitude.
\end{enumerate}

Requirement (R2) follows from the Yang--Baxter equation, the inversion (unitarity) relation, and the commutativity of scattering matrices acting on disjoint tensor positions. These relations are known to hold for our model for all parameter values \cite{LeeJSTAT2026}. Requirement (R1) does not follow from (R2). For our model, (R1) amounts to the invertibility of a family of finite matrices built recursively from the boundary relation. Povolotsky also needed to reduce many-particle interactions to two-particle boundary conditions in an analysis of zero-range chipping models \cite[Section~3]{Povolotsky-2}. We will derive the collision system for our model explicitly in \cref{sec:prelim}, starting with the case of three particles. In \cref{sec:killed}, we will prove that this system has a unique solution and then apply the integrability criterion from \cite{LeeJSTAT2026}.

By \emph{full reduction}, we mean that (R1) holds for every finite species composition and every $\mu\in[0,1]^N$.

\subsection{Previous Results}\label{subsec:previous}

The long-range swap model first appeared in \cite{Lee2026}, where the second author showed that it is integrable via the coordinate Bethe ansatz and computed its transition probabilities. The follow-up article \cite{LeeJSTAT2026} added the species-dependent parameters $\mu_a$. (For rightward encounters, $\mu_a=0$ is blocking, and $\mu_a=1$ is pushing.) Theorem~2.1 of \cite{LeeJSTAT2026} establishes the Yang--Baxter equation on the whole cube $[0,1]^N$ by reducing it to the three-species calculation in Theorem~3.10 of that article. By \cite[Proposition~2.2]{LeeJSTAT2026}, it remains to prove that the matrices in the recursion of \cite[Eq.~(28)]{LeeJSTAT2026} are invertible. Let $\B_i$ and $\Bp_i$ be the boundary matrices from \cref{sec:prelim}, which encode the two-particle interaction. Set
\begin{equation}\label{eq:intro-recursion}
\A_0=\Id,\qquad
\X_k=\B_{k+1}\A_{k-1}^{-1}\Bp_k,\qquad
\A_k=\Id-\X_k.
\end{equation}
Of course, $\X_k$ is only defined if $\A_{k-1}$ is invertible. In \cite{LeeJSTAT2026}, this was verified for all species compositions when $\mu_a\in\{0,1\}$ for all $a$. For $\mu\in(0,1)^N$, the second author established invertibility in three classes of sectors \cite[Theorem~2.4]{LeeJSTAT2026}, namely, those with one species, those with all species distinct, and those in which all but one particle have the same species. The general case was left open in \cite[Remark~3.1]{LeeJSTAT2026}.

The Lean proof of 8 October 2026 established pivot invertibility on the full word space (see \cref{thm:full}(i) below). Its exit argument, \href{https://github.com/the-omega-institute/trureturing/blob/0bb02e9e3cb57c4034c5762c079e498b20f8b64a/D5/S3/StatisticalMechanics/LongRangeSwap/LeeCollisionExit.lean}{\texttt{LeeCollisionExit.Path.exits}}, gives a path of positive probability to the boundary in at most $2Nm$ steps for $m$ interior levels. In \cref{sec:killed} we use the same choice of direction at equal pairs to bound the tail of the absorption time. We then identify $\X_k$ as a first-return kernel.

This interpretation lets us compute the eigenvalues of $\X_k$ and $\A_k$, with algebraic multiplicities, in \cref{thm:spectrum}. \Cref{thm:norms} gives sharp norm bounds. For example, $\|\A_k^{-1}\|_\infty\leq 2$ for every admissible $k$, where $\|\cdot\|_\infty$ is the maximum absolute row-sum norm; this bound is the same for any number of particles, any number of species, any species composition, and any interpolation parameters.

\subsection{Proof Strategy}

Two standard Markov chain tools enter the proof. The fundamental matrix gives expected visit counts before absorption, and censoring records successive visits to a chosen level (see \cref{rem:qbd}). The swap rule tells us why absorption occurs even at the endpoints of the parameter cube and why the censored kernel is triangular after reordering.

The collision system has coefficient matrix $\T_m=\Id-\Pmat_m$, where $m$ is the number of interior marker levels, and the recursion \eqref{eq:intro-recursion} is what one obtains by eliminating the unknowns of this system one block at a time. To solve the system by this elimination and back substitution, we need every leading principal block submatrix of $\T_m$ to be invertible. Given this, taking Schur complements one at a time shows that the pivots $\A_k$ exist and are invertible.

The matrix $\Pmat_m$ turns out to be the transition matrix, restricted to interior states, of an auxiliary killed Markov chain; we define this chain in \cref{subsec:chain}. A state is a species word with a marker between two adjacent letters. At each step, the two letters on either side of the marker trade places, and the marker moves one position to the left or right. Once the marker leaves the block, the chain is killed. The smaller of the two letters adjacent to the marker is called the \emph{carrier}. The carrier never increases. At an equal pair, take the more likely step, breaking ties to the left. While the carrier stays fixed, this route can change direction at most once. Since the carrier can drop only finitely many times, the marker reaches the boundary (\cref{lem:routing}). For a fixed block, the length of this route is bounded, and the chain follows it with probability at least some positive constant that works for all interpolation parameters (including $0$ and $1$). It follows (\cref{prop:green}) that the chain is absorbed almost surely and that $\rho(\Pmat_m)<1$. Thus, $\T_m^{-1}=\sum_{r\geq0}\Pmat_m^r\geq0$ is the Green matrix of the chain, so its entries count expected visits to interior states before killing. Since the same argument works for every leading subsystem, the recursive elimination is valid. Along the way, we also see that the solution of the collision system expresses each hidden value in terms of the two boundary values, with coefficients given by exit probabilities of the chain.

\Cref{subsec:schur} gives a probabilistic interpretation of the Schur complements. Suppose $m=k+1$. If we eliminate levels $1,\ldots,k$ from $\T_{k+1}$, then we are effectively \emph{censoring} the chain, i.e., only looking at it when it visits the terminal level $k+1$ (before killing). The transition kernel of this censored chain is the first-return kernel $\X_k$ of the original chain, and $\A_k=\Id-\X_k$ is the remaining pivot. The entries of $\X_k$ are probabilities of returning before being killed. Therefore, $\X_k$ is substochastic, meaning that its entries are nonnegative and each row sum is at most $1$. This allows us to study the recursively defined matrices using paths of the chain.

In \cref{sec:spectrum}, we analyze the first-return kernel. Whenever a first return changes the word, the last two active letters of the new word are strictly increasing. The next step must then take the marker out of the block, so the new word indexes a zero row of $\X_k$. Consequently, $\X_k=\D_k+\mathbf Q_k$, where $\D_k$ is diagonal and $\mathbf Q_k\D_k=\mathbf Q_k^2=0$. Ordering the words appropriately makes $\X_k$ upper triangular, so its eigenvalues (with algebraic multiplicity) are its diagonal entries. Along a path that contributes to a diagonal entry, the carrier stays constant. The same is true of the \emph{background}, which is the word obtained by deleting one copy of the carrier from the two letters next to the marker. If we suppress the deterministic passages through larger species, we obtain an embedded nearest-neighbor random walk in which a decrease of the carrier counts as a failure. A one-dimensional gambler's-ruin calculation then determines the diagonal entries explicitly, and hence the complete spectra of $\X_k$ and $\A_k$. By combining this description of returns with estimates on return probabilities, we obtain the sharp uniform bounds on $\|\X_k\|_\infty$ and $\|\A_k^{-1}\|_\infty$.

\subsection{Outline}
In \cref{sec:prelim}, we introduce the model, the collision system, and the auxiliary chain. We state our main theorems in \cref{sec:main}. In \cref{sec:killed}, we prove that the auxiliary chain is absorbed almost surely, establish invertibility, identify the first-return operators, and complete the proof of integrability. \Cref{sec:spectrum,sec:bounds} are devoted to computing the spectra and proving the sharp norm bounds.

\section{Preliminaries}\label{sec:prelim}

In \crefrange{subsec:model}{subsec:block}, we recall the model, its two-particle boundary relation, and the collision systems arising from this relation; we follow \cite[Section~2.2 and Sections~3.1--3.3]{LeeJSTAT2026}, though we use our own notation. In \cref{subsec:chain}, we introduce the auxiliary Markov chain on which our proofs rely. Finally, we state the integrability criterion in \cref{subsec:criterion}.

\subsection{Configurations and Local Dynamics}\label{subsec:model}

Fix a finite ordered set $[N]=\{1,\ldots,N\}$ of species; we say a species with a larger label is \dfn{stronger}. Consider $n\geq2$ particles on $\mathbb Z$. A coordinate tuple $X=(x_1,\ldots,x_n)\in\mathbb Z^n$ is \dfn{admissible} if $x_1<\cdots<x_n$. A \dfn{physical configuration} is a pair
\[
(X,w)=(x_1,\ldots,x_n;\,w_1\cdots w_n),
\]
where $X$ is admissible and $w_i\in[N]$ is the species of the particle at $x_i$. The \dfn{composition} of a word $w$ is the tuple $M=(M_1,\ldots,M_N)$, where $M_a$ is the number of letters of $w$ equal to $a$; note that $\sum_aM_a=n$. Let $\Om_M$ be the set of words with composition $M$, and let $V_M=\realR^{\Om_M}$ be the space of real-valued functions on $\Om_M$. The dimension of $V_M$ is $|\Om_M|=n!/\prod_aM_a!$. We will also use the \dfn{full word space} $\Om=[N]^n$ and the space $V=\realR^{\Om}=\bigoplus_MV_M$. The operators that we consider act on species words and preserve compositions, so they are block diagonal with respect to this decomposition.

Each particle has a rightward clock of rate $p$ and a leftward clock of rate $q$, where $p,q\geq0$ and $p+q=1$. All clocks are independent, with exponential waiting times for positive rates. A clock of rate $0$ never rings. When one of these clocks rings, the particle attempts to move one step in the corresponding direction. If the target site is empty, then the particle moves there. Otherwise, the moving particle, which we call the \dfn{active particle}, encounters the particle occupying the target site, which we call the \dfn{resident}. This encounter is resolved in one of two ways. Suppose an active particle moving to the right meets a resident at site~$y$. There are two possibilities, which we call \dfn{passing} and \dfn{exchange}. If the active particle passes, then the resident stays at $y$, and the active particle moves on to $y+1$. If the active particle exchanges with the resident, then the active particle stays at $y$, and the resident is displaced to $y-1$.
For an active particle moving to the left, we use the same definitions, but with $y+1$ and $y-1$ interchanged.

Which of the two resolutions occurs depends on the species of the two particles. If they have different species, then the \dfn{priority rule} applies regardless of the direction of motion: the active particle passes a stronger resident and exchanges with a weaker one. If both particles have the same species $a$, then we make a fresh random choice that is independent of the clocks and of all previous resolution choices. Fix $\mu_a\in[0,1]$, and let $\lambda_a=1-\mu_a$. In a rightward encounter, the active particle passes the resident with probability $\mu_a$ and exchanges with it with probability $\lambda_a$. In a leftward encounter, these two probabilities are interchanged: passing has probability $\lambda_a$, and exchange has probability $\mu_a$.

For example, suppose two particles of species $a$ occupy the sites $x$ and $x+1$, the site $x+2$ is empty, and the left particle attempts to move to the right. Exchange leaves the configuration unchanged, whereas passing results in particles at $x+1$ and $x+2$. Thus, for rightward motion, $\mu_a=0$ corresponds to the blocking rule of the exclusion process, while $\mu_a=1$ corresponds to the pushing rule of the drop--push process \cite{Schutz-Ramaswamy-Barma}. When there is only one species, the intermediate values of $\mu_a$ give the one-parameter family from \cite{Ali} when $q=0$ and its two-sided extension from \cite{Ali2} in general. For a single species with $p,q>0$, the endpoint $\mu_a=0$ gives the homogeneous PushASEP of \cite{Borodin-Ferrari-2008}, which has rightward blocking and leftward pushing; the endpoint $\mu_a=1$ is obtained from this model by reflecting space and interchanging $p$ and $q$.

It is possible for a local resolution to move a particle onto an occupied site. After passing, the active particle arrives at the next site in its direction of motion. After an exchange, the resident is displaced to the site that the active particle came from. That site is empty if the encounter came right after the initial jump; otherwise, it is still occupied by the particle that the previous resolution put there. Whenever the particle that just moved arrives at an occupied site, a new encounter takes place: the particle that just moved is the active particle, and the particle already at that site is the resident. We then apply the rules again, using the species and direction of motion of the new active particle. (This direction might be different from the direction of the jump that started the event.) We call this sequence of local resolutions a \dfn{cascade}. The cascade ends when the particle that just moved arrives at an empty site. We state a bound on the number of resolutions below and prove it immediately after \cref{prop:green}.

The whole cascade is part of a single clock event and takes no physical time. Its intermediate stages, in which some site holds two particles, are called \dfn{hidden states}; they are not physical configurations. If the cascade involves no encounter between particles of the same species, then it is deterministic, and its net effect is the long-range swap from \cite{Lee2026}: the jumping particle passes the stronger particles ahead of it and then either exchanges positions with the first weaker particle that it meets or settles on the first empty site. In the former case, the displaced weaker particle passes all the intervening particles on its way back to the vacated site. For intermediate equal-species parameters, a cascade can contain arbitrarily many local resolutions, even when there are only three particles. The example in \cref{subsec:three} shows how repeated resolutions show up in the boundary equations. The algebraic counterpart of a single local resolution is the two-particle boundary relation \eqref{eq:boundary}, and the algebraic counterpart of a cascade is the collision system \eqref{eq:system}.

\begin{lemma}[Termination of physical cascades]\label[lemma]{lem:physical}
Suppose the initial jump creates a doubly occupied site. Let $m$ be the number of sites in the maximal interval of occupied sites containing it, and let $r$ be the number of distinct species among the $m+1$ particles in this interval. Write $T$ for the number of local resolutions in the cascade and set $L=2rm$. For every such initial hidden state and every $\mu\in[0,1]^N$,
\[
\PP(T>jL)\leq (1-2^{-L})^j,\qquad j=0,1,2,\ldots.
\]
In particular, the cascade terminates almost surely.
\end{lemma}

\subsection{Boundary Matrices and the Row Convention}\label{subsec:matrices}

For a word $w$ and $1\leq i<n$, let $s_iw$ be the word obtained from $w$ by swapping the letters in positions $i$ and $i+1$. For $a,b\in[N]$, define the weights
\begin{equation}\label{eq:weights}
\pL(a,b)=
\begin{cases}
1,&a>b,\\
\mu_a,&a=b,\\
0,&a<b,
\end{cases}
\qquad
\pR(a,b)=1-\pL(a,b)=
\begin{cases}
0,&a>b,\\
\lambda_a,&a=b,\\
1,&a<b.
\end{cases}
\end{equation}
We chose this notation to avoid confusion with the jump rates $p$ and $q$; the subscripts refer to the direction in which the marker from \cref{subsec:chain} moves. The \dfn{boundary matrices} $\B_i$ and $\Bp_i$ act on a function $f\colon\Om_M\to\realR$ via
\begin{equation}\label{eq:row-action}
(\B_if)(w)=\pL(w_i,w_{i+1})\,f(s_iw)\quad\text{and}\quad
(\Bp_if)(w)=\pR(w_i,w_{i+1})\,f(s_iw).
\end{equation}
Equivalently, the row of $\B_i$ indexed by $w$ has at most one nonzero entry, namely, the entry $\pL(w_i,w_{i+1})$ in the column indexed by $s_iw$; the same holds for $\Bp_i$, with $\pR$ in place of $\pL$. If $w_i=w_{i+1}$, then $s_iw=w$, so this entry lies on the diagonal. Both matrices are nonnegative. Since $\pL+\pR=1$, their sum is the permutation matrix of $s_i$. In other words,
\begin{equation}\label{eq:rows-one}
\bigl((\B_i+\Bp_i)f\bigr)(w)=f(s_iw),
\quad\text{so}\quad
(\B_i+\Bp_i)\one=\one,
\end{equation}
where $\one$ is the constant function with value $1$.

Let $\B$ and $\Bp$ be the $N^2\times N^2$ matrices whose rows and columns are indexed by ordered pairs of species and whose entries are
\[
\B_{ab,cd}=\pL(a,b)\,\mathbf1_{\{(c,d)=(b,a)\}}\quad\text{and}\quad
\Bp_{ab,cd}=\pR(a,b)\,\mathbf1_{\{(c,d)=(b,a)\}}.
\]
For example, when there are two species, these matrices are given in the ordered basis $11,12,21,22$ by
\begin{equation}\label{eq:two-matrices}
\B=\begin{pmatrix}
\mu_1&0&0&0\\0&0&0&0\\0&1&0&0\\0&0&0&\mu_2
\end{pmatrix}\quad\text{and}\quad
\Bp=\begin{pmatrix}
\lambda_1&0&0&0\\0&0&1&0\\0&0&0&0\\0&0&0&\lambda_2
\end{pmatrix}.
\end{equation}
Under the natural identification $V\cong(\realR^N)^{\otimes n}$, we have
\[
\B_i=\Id_N^{\otimes(i-1)}\otimes\B\otimes
\Id_N^{\otimes(n-i-1)},
\]
where $\Id_N$ is the $N\times N$ identity matrix; a similar formula holds for $\Bp_i$. The restrictions of these matrices to the invariant subspace $V_M$ are given by \eqref{eq:row-action}.

\begin{remark}\label[remark]{rem:convention}
Our matrices are the same as those in \cite[Eq.~(7)]{LeeJSTAT2026} (we have not transposed them), but we will read them in two different ways. In the \emph{physical reading}, which is used for the transition function in \cite{LeeJSTAT2026}, the row index is the species word after a local resolution, and the column index is the word before it. In the auxiliary chain from \cref{subsec:chain}, the row index is the current state, and the column index is the next state of a discrete-time step; thus, the roles of the two indices are reversed relative to the physical reading. The second reading is a probabilistic interpretation of the boundary-value problem \eqref{eq:system}. Throughout, norms are computed in this convention, so $\norminf{C}=\max_w\sum_v|C_{w,v}|$.
\end{remark}

\subsection{Free Evolution and the Two-Particle Boundary Relation}\label{subsec:boundary}

Consider a function $U(X;t)$ of $X\in\mathbb Z^n$ and $t\geq0$ with values in $V_M$. (A good example to keep in mind is a column of the matrix-valued transition function from \cite{LeeJSTAT2026}.) Following the usual approach to the coordinate Bethe ansatz for exclusion-type processes \cite{Schutz-1997,Tracy-Widom-2008}, we replace the master equation on admissible tuples by a \dfn{free equation} on all of $\mathbb Z^n$,
\begin{equation}\label{eq:free}
\frac{d}{dt}U(X;t)
=\sum_{i=1}^n\bigl(pT_i^-+qT_i^+-1\bigr)U(X;t),
\end{equation}
together with a boundary relation. Here, $(T_i^\pm U)(X;t)=U(T_i^\pm X;t)$, where $T_i^\pm X$ is obtained from $X$ by replacing the coordinate $x_i$ with $x_i\pm1$. If $X$ is admissible and no two particles are adjacent, then every argument on the right-hand side of \eqref{eq:free} is admissible, and \eqref{eq:free} is the evolution equation for $n$ independent particles. If $x_{i+1}=x_i+1$ for some $i$, then each of the shifted tuples $T_i^+X$ and $T_{i+1}^-X$ has two equal coordinates. We eliminate the values of $U$ at such tuples using the \dfn{two-particle boundary relation} of \cite[Eq.~(23)]{LeeJSTAT2026}
\begin{equation}\label{eq:boundary}
U(\ldots,x,x,\ldots;t)
={}\B_iU(\ldots,x-1,x,\ldots;t)+\Bp_iU(\ldots,x,x+1,\ldots;t),
\end{equation}
which we impose for all $1\leq i<n$ and $x\in\mathbb Z$. In \eqref{eq:boundary}, the displayed coordinates are in positions $i$ and $i+1$, and the other coordinates are the same in all three terms. For a single species, \eqref{eq:boundary} is (in our notation) the scalar boundary condition $U(x,x)=\mu\,U(x-1,x)+\lambda\,U(x,x+1)$ from \cite{Ali,Ali2}.

The relation \eqref{eq:boundary} encodes the rules from \cref{subsec:model}. To see this, let $n=2$, and consider an admissible pair $(x,x+1)$. By \eqref{eq:boundary}, the rightward term $pU(x,x;t)$ of \eqref{eq:free} equals $p\,[\B_1U(x-1,x;t)+\Bp_1U(x,x+1;t)]$. In the physical reading from \cref{rem:convention}, the first summand accounts for the jumps from $(x-1,x)$ in which the active particle passes the resident, while the second accounts for the attempted jumps from $(x,x+1)$ that are resolved by exchange. In each case, the word $w=w_1w_2$ obtained after the resolution consists of the resident's species $w_1$ followed by the active particle's species $w_2$, and one can check that $\pL(w_1,w_2)$ and $\pR(w_1,w_2)$ agree with the probabilities of passing and exchange from \cref{subsec:model}. The leftward term $qU(x+1,x+1;t)$ works similarly, except that $w_1$ is now the species of the active particle, the $\B_1$ summand corresponds to exchange, the $\Bp_1$ summand corresponds to passing, and the equal-species probabilities are swapped. Because a single relation handles both the terms $pT_i^-$ and the terms $qT_i^+$, the matrices that show up when we reduce collisions are independent of $p$ and $q$.

When $n=2$, both arguments on the right-hand side of \eqref{eq:boundary} are admissible. However, when there are three or more particles, an argument on the right-hand side could again have two equal coordinates (now in a neighboring pair of positions), in which case we must apply the relation again. It is this propagation, rather than the two-particle rule itself, that creates the invertibility problem.

\subsection{A Three-Particle Example}\label{subsec:three}

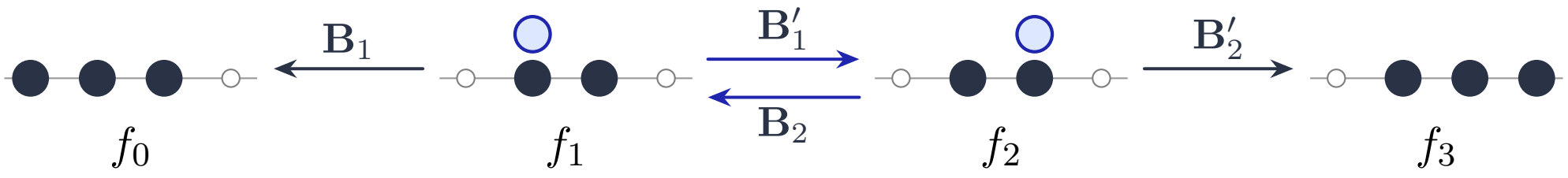
\begin{figure}[htbp]
\centering
\begin{tikzpicture}[x=1cm,y=1cm]
  % Four lattice sites in each panel, from x-1 to x+2.
  \foreach \j/\occupied in {0/{0,1,2},1/{1,2},2/{1,2},3/{1,2,3}}{
    \begin{scope}[shift={({3.65*\j},0)}]
      \draw[black!40] (-1.06,0)--(1.06,0);
      \foreach \i in {0,...,3}
        \draw[black!50,fill=white] ({.56*(\i-1.5)},0) circle (2.1pt);
      \foreach \i in \occupied
        \filldraw[draw=swapink,fill=swapink] ({.56*(\i-1.5)},0) circle (4.2pt);
      \ifnum\j=1
        \filldraw[draw=swapblue,fill=swappale,line width=.8pt] (-.28,.37) circle (4.2pt);
      \fi
      \ifnum\j=2
        \filldraw[draw=swapblue,fill=swappale,line width=.8pt] (.28,.37) circle (4.2pt);
      \fi
      \node at (0,-.58) {$f_{\j}$};
    \end{scope}
  }
  \draw[swap arrow] (2.45,.08)--node[swap weight,above] {$\B_1$} (1.20,.08);
  \draw[swap arrow,swapblue] (4.84,.16)--node[swap weight,above] {$\Bp_1$} (6.11,.16);
  \draw[swap arrow,swapblue] (6.11,-.16)--node[swap weight,below] {$\B_2$} (4.84,-.16);
  \draw[swap arrow] (8.50,.08)--node[swap weight,above] {$\Bp_2$} (9.75,.08);
\end{tikzpicture}
\caption{The two equations in \eqref{eq:three}. Each panel shows the sites
$x-1,x,x+1,x+2$ from left to right. Stacked dots indicate a repeated
coordinate. Reading the arrow labels along $f_2\to f_1\to f_2$ gives
the product $\B_2\Bp_1$ in \eqref{eq:first-pivot}.}
\label{fig:three}
\end{figure}

Let us first consider a system of three particles with no spectators. Suppressing the time variable, we let
\[
f_0=U(x-1,x,x+1),\quad f_1=U(x,x,x+1),\quad
f_2=U(x,x+1,x+1),\quad f_3=U(x,x+1,x+2).
\]
The arguments of $f_0$ and $f_3$ are admissible, while those of $f_1$ and $f_2$ are not. Applying \eqref{eq:boundary} to $f_1$ and $f_2$ yields the coupled equations
\begin{equation}\label{eq:three}
f_1=\B_1f_0+\Bp_1f_2,\qquad
f_2=\B_2f_1+\Bp_2f_3;
\end{equation}
each of the two hidden values appears in the equation for the other (see \cref{fig:three}). Substituting the first equation into the second, we obtain
\begin{equation}\label{eq:first-pivot}
(\Id-\B_2\Bp_1)f_2=\B_2\B_1f_0+\Bp_2f_3.
\end{equation}
Hence, even a seemingly local resolution already requires us to invert a matrix, namely, the first nontrivial pivot $\A_1=\Id-\X_1$ of the recursion \eqref{eq:intro-recursion}, where $\X_1=\B_2\Bp_1$. If all three particles have species $a$, then this matrix is the scalar $1-\mu_a\lambda_a\geq3/4$, and its inverse is $\sum_{r\geq0}(\mu_a\lambda_a)^r$. The factor $\mu_a\lambda_a$ is the weight of one round trip between the two hidden values, and the series sums over the number of round trips. Our general proof extends this interpretation to arbitrary species words and to blocks of arbitrary length.

\subsection{The General Collision System}\label{subsec:block}

A shift of a single coordinate of an admissible tuple by one unit creates at most one repeated coordinate. Consider a non-admissible tuple obtained in this way. Its \dfn{active block} consists of all particles in the maximal interval of consecutive occupied sites containing the repeated coordinate; the other particles are called \dfn{spectators}. Let $m+1$ be the number of particles in the active block, where $1\leq m\leq n-1$. These particles occupy $m$ distinct sites, one of which is occupied twice.

Suppose the active block occupies the word positions $j,\ldots,j+m$. To lighten notation, we relabel these positions as $1,\ldots,m+1$. Within the block, $w_i$ denotes the $i$-th letter, and $s_i,\B_i,\Bp_i$ act on the positions $i,i+1$ of the block (i.e., on the original word positions $j+i-1,j+i$). Spectator coordinates and letters do not change, so we leave them implicit. All boundary matrices still act on the same space $V_M$ of full species words.

For $1\leq i\leq m$, let
\begin{equation}\label{eq:collision-tuples}
\Gamma_i=(x,x+1,\ldots,x+i-2,x+i-1,x+i-1,x+i,\ldots,x+m-1)
\end{equation}
be the tuple in which the $m+1$ particles occupy the $m$ consecutive sites $x,\ldots,x+m-1$ and the site $x+i-1$ is occupied twice, by the particles in positions $i$ and $i+1$ (if the initial list $x,\ldots,x+i-2$ or the final list $x+i,\ldots,x+m-1$ is empty, then we omit it). Also, let
\[
\Gamma_0=(x-1,x,\ldots,x+m-1),\qquad
\Gamma_{m+1}=(x,x+1,\ldots,x+m).
\]
Because the active occupied interval is maximal, neither $x-1$ nor $x+m$ is occupied by a spectator. Therefore, the endpoint tuples $\Gamma_0$ and $\Gamma_{m+1}$ are admissible, even when we take the spectator coordinates into account. Let $f_i=U(\Gamma_i;t)$ for $0\leq i\leq m+1$. Applying \eqref{eq:boundary} to the repeated coordinate of $\Gamma_i$, we obtain the \dfn{collision system}
\begin{equation}\label{eq:system}
f_i=\B_if_{i-1}+\Bp_if_{i+1},\qquad 1\leq i\leq m,
\end{equation}
which is \cite[Eq.~(26)]{LeeJSTAT2026} with $f_i=W_{m,i}$. We regard the boundary values $f_0$ and $f_{m+1}$ as given, and we treat the hidden values $f_1,\ldots,f_m$ as unknowns. The coefficient matrix acts on $(f_1,\ldots,f_m)\in V_M^{\oplus m}$ and is given by
\begin{equation}\label{eq:T}
\T_m=\begin{pmatrix}
\Id&-\Bp_1&0&\cdots&0\\
-\B_2&\Id&-\Bp_2&\ddots&\vdots\\
0&-\B_3&\Id&\ddots&0\\
\vdots&\ddots&\ddots&\ddots&-\Bp_{m-1}\\
0&\cdots&0&-\B_m&\Id
\end{pmatrix}=\Id-\Pmat_m;
\end{equation}
the right-hand side of the $i$-th equation is $\mathbf1_{\{i=1\}}\B_1f_0+\mathbf1_{\{i=m\}}\Bp_mf_{m+1}$. If $m=1$, then $\T_1=\Id$, and the system consists of the boundary relation alone.

Performing block Gaussian elimination on \eqref{eq:system}, beginning with the first equation, leads to the recursion \eqref{eq:intro-recursion}. To see this, write the first equation as $\A_0f_1=\mathbf E_1f_0+\Bp_1f_2$, where $\A_0=\Id$ and $\mathbf E_1=\B_1$. Now let $1\leq k<m$, and assume that the equation at level $k$ has been rewritten as $\A_{k-1}f_k=\mathbf E_kf_0+\Bp_kf_{k+1}$, where $\A_{k-1}$ is invertible. Plugging this into the equation at level $k+1$ gives
\[
\bigl(\Id-\B_{k+1}\A_{k-1}^{-1}\Bp_k\bigr)f_{k+1}
=\B_{k+1}\A_{k-1}^{-1}\mathbf E_kf_0+\Bp_{k+1}f_{k+2}.
\]
The coefficient matrix of this new equation is $\A_k=\Id-\X_k$, and we set $\mathbf E_{k+1}=\B_{k+1}\A_{k-1}^{-1}\mathbf E_k$. It follows that if all of the elimination steps are justified, then $\A_0,\ldots,\A_{m-1}$ are the pivots of $\T_m$; each of them acts on $V_M$. If these pivots are invertible, then we can start from the prescribed value $f_{m+1}$ and use back substitution to find $f_m,\ldots,f_1$.

Let $1\leq m'\leq m$. The leading $m'\times m'$ block submatrix of $\T_m$ looks exactly like $\T_{m'}$, except that its blocks act on the original word space $V_M$. It keeps the equations at levels $1,\ldots,m'$ and regards levels $0$ and $m'+1$ as boundary levels. When $m'<m$, the right boundary is artificial: it does not have to represent an admissible configuration of the full particle system. However, our invertibility argument only uses the coefficient matrix (with arbitrary boundary data), so this causes no problems. One can also consider these systems on $V=\realR^{\Om}$ instead of $V_M$; either way, the space of species words stays the same throughout the elimination.

Note that for $k\geq1$, the matrices $\X_k$ and $\A_k$ act on $k+2$ consecutive letters, while $\Pmat_m$ involves $m$ marker levels and $m+1$ active letters. To view $\X_k$ as the first-return operator at the terminal marker level, we set $m=k+1$. Back in the original indexing of words, a pair $(j,k)$ with $j\geq1$, $k\geq1$, and $j+k+1\leq n$ is called an \dfn{admissible block}, and $w_j,\ldots,w_{j+k+1}$ are its active letters. We will suppress the dependence of $\X_k$ and $\A_k$ on $j$. We stress that this is a purely algebraic notion of a block; we do not require any maximality condition on a physical configuration.

\subsection{The Auxiliary Killed Chain}\label{subsec:chain}

Written in the row convention, the collision system says that
\[
f_i(w)
=\pL(w_i,w_{i+1})\,f_{i-1}(s_iw)
 +\pR(w_i,w_{i+1})\,f_{i+1}(s_iw).
\]
The two weights are nonnegative and add up to $1$, so this looks like a harmonicity equation for a Markov chain. We now define this chain, which we call the \dfn{auxiliary chain}; it runs in discrete time, and its states record a marker position together with a word. As discussed in \cref{rem:convention}, one should think of a step of the auxiliary chain as representing a collision equation; its probabilities need not agree with those of a physical resolution in a cascade.

The matrix $\Pmat_m$ from \eqref{eq:T} has nonnegative entries. If $m\geq2$, then the rows of $\Pmat_m$ at levels $2,\ldots,m-1$ have sum $1$, whereas the rows at levels $1$ and $m$ are missing the boundary blocks $\B_1$ and $\Bp_m$, so their sums are at most $1$. If $m=1$, then $\Pmat_1=0$. In any case, $\Pmat_m$ is substochastic, and it will serve as the transition matrix of the chain restricted to interior states.

As before, we use the conventions of \cref{subsec:block} for the active block. Our state space is $\{0,1,\ldots,m+1\}\times\Om_M$, and we call a state $(i,w)$ with $1\leq i\leq m$ an \dfn{interior state}. It is helpful to imagine the word $w$ with a marker inserted between the $i$-th and $(i+1)$-st letters of the active block; the pair $(w_i,w_{i+1})$ of letters adjacent to the marker is the \dfn{active pair}. The chain moves from an interior state according to the rule
\begin{align}\label{eq:chain}
(i,w)&\longrightarrow(i-1,s_iw)
&&\text{with probability }\pL(w_i,w_{i+1}),\notag\\
(i,w)&\longrightarrow(i+1,s_iw)
&&\text{with probability }\pR(w_i,w_{i+1}).
\end{align}
The states with marker level $0$ or $m+1$ are absorbing. When the chain reaches one of these states, we say it is \dfn{killed}, and we retain the word at that moment. We write $(Z_r)_{r\geq0}$ for the chain, and we write $\PP_z$ and $\EE_z$ for its law and expectation when it starts at the state $z$. Let
\[
\zeta=\inf\{r\geq0:\ Z_r\notin\{1,\ldots,m\}\times\Om_M\}
\]
be the \dfn{killing time}. By \eqref{eq:row-action}, the transition probabilities between interior states are the entries of $\Pmat_m$. Moreover, the amount by which a row sum of $\Pmat_m$ falls short of $1$ is the probability that the chain is killed in one step from the corresponding state.

Let us describe the chain more concretely. At each step, the two letters of the active pair are swapped, and the marker moves one position. When the two letters are different, the step is forced, and the marker moves to the side of the larger letter. To be precise, if $a<b$, then
\[
\cdots a\mid b\cdots\ \longrightarrow\ \cdots b\,a\mid\cdots,
\qquad
\cdots b\mid a\cdots\ \longrightarrow\ \cdots\mid a\,b\cdots.
\]
When the two letters are both $a$, the word stays the same, and the marker moves left with probability $\mu_a$ and right with probability $\lambda_a$. Notice that in all cases, as long as the marker remains inside the block, the smaller letter of the active pair also belongs to the new active pair. In other words, the marker carries the smaller letter along with it. We will build on this simple observation in \cref{sec:killed} (see \cref{lem:carrier}) to prove that the chain is killed almost surely from every interior state, with bounds that do not depend on the parameters.

\subsection{The Integrability Criterion}\label{subsec:criterion}

We now make the scattering condition from \cref{subsec:meaning} explicit. Fix the spectral parameters at all positions except $i$ and $i+1$. Let $A_{uv}$ and $A_{vu}$ be the respective amplitudes of $u^{x_i}v^{x_{i+1}}$ and $v^{x_i}u^{x_{i+1}}$, with the common factors suppressed. Substituting these two terms into \eqref{eq:boundary} gives
\[
C_i(u,v)A_{uv}+C_i(v,u)A_{vu}=0,\qquad
C_i(u,v)=\Id-u^{-1}\B_i-v\Bp_i.
\]
Since $C_i(u,v)$ tends to $\Id$ as $u^{-1},v\to0$, it is generically invertible. For generic nonzero $u,v$ away from the poles, the two-particle scattering relation is therefore
\[
A_{vu}=R_i(v,u)A_{uv},\qquad
R_i(v,u)=-C_i(v,u)^{-1}C_i(u,v).
\]
For any two species $a<b$, the local matrix in the ordered basis $aa,ab,ba,bb$ agrees with \cite[Eq.~(36)]{LeeJSTAT2026} upon setting $u=\xi_\alpha$ and $v=\xi_\beta$. The inversion relation $R_i(u,v)R_i(v,u)=\Id$ follows immediately as a rational identity.

\begin{definition}\label[definition]{def:cba}
Fix $p,q\geq0$ with $p+q=1$, a composition $M$, and a vector $\mu=(\mu_1,\ldots,\mu_N)\in[0,1]^N$. The long-range swap model is \dfn{coordinate-Bethe-ansatz integrable} if it satisfies the following two conditions.
\begin{enumerate}[(R1)]
\item (\emph{Many-particle reduction}) For each $1\leq m\leq n-1$, each interval of $m+1$ consecutive word positions, and all boundary data $f_0,f_{m+1}\in V_M$, there is exactly one solution $(f_1,\ldots,f_m)\in V_M^{\oplus m}$ of the collision system~\eqref{eq:system}.
\item (\emph{Scattering consistency}) The scattering matrices $R_i$ satisfy the Yang--Baxter equation, the inversion (unitarity) relation, and commutativity on disjoint tensor positions, where all of these are understood as rational identities in the spectral parameters.
\end{enumerate}
\end{definition}

Condition (R1) states that $\T_m$ is invertible on $V_M^{\oplus m}$ for every block; the block pivots $\A_k$ of $\T_m$ act on $V_M$. Since every leading principal block submatrix has the same collision-system form on the same space of species words, (R1) is equivalent to the existence and invertibility of all of the pivots $\A_k$ in \eqref{eq:intro-recursion} for every admissible block (see \cref{prop:pivots}). Neither condition involves the jump rates $p$ and $q$; indeed, the collision matrices and the scattering matrices are determined by the same boundary relation for both jump directions.

The Yang--Baxter equation holds on the closed parameter cube by \cite[Theorem~2.1 and Section~3.5]{LeeJSTAT2026}. Together with inversion and commutativity on disjoint tensor positions, this proves (R2). Thus (R1) is the remaining step in the reduction principle of \cite[Proposition~2.2 and Section~3.3]{LeeJSTAT2026}. We use integrability in this algebraic sense throughout. We make no claim about completeness of the Bethe eigenfunctions.

\section{Main Results}\label{sec:main}

\Cref{thm:full} resolves the collision-reduction problem and establishes integrability via the coordinate Bethe ansatz. \Cref{thm:spectrum,thm:norms} determine the spectra of the return operators and their complementary pivots, and they provide sharp uniform norm bounds. We prove these results in \crefrange{sec:killed}{sec:bounds}.

\subsection{Full Reduction and Integrability}

\begin{theorem}\label{thm:full}
Fix $n\geq2$, a species composition $M$ with $\sum_a M_a=n$, and a parameter vector $\mu=(\mu_1,\ldots,\mu_N)\in[0,1]^N$.
\begin{enumerate}[\normalfont(i)]
\item For every $1\leq m\leq n-1$ and every interval of $m+1$ consecutive word positions, the matrix $\T_m$ is invertible on $V_M^{\oplus m}$, and
\begin{equation}\label{eq:green-main}
\T_m^{-1}=\sum_{r=0}^\infty\Pmat_m^r\geq0
\end{equation}
entrywise. Hence, the collision system~\eqref{eq:system} has a unique solution $(f_1,\ldots,f_m)\in V_M^{\oplus m}$ for arbitrary boundary data $f_0,f_{m+1}\in V_M$. Moreover, all of the pivots $\A_0,\ldots,\A_{m-1}$ of the recursion~\eqref{eq:intro-recursion} are well defined and invertible as operators on $V_M$.
\item For each such collision system and each $1\leq i\leq m$, the unique solution is given by
\begin{equation}\label{eq:harmonic-main}
f_i=\mathbf H_i^{\mathrm L}f_0+\mathbf H_i^{\mathrm R}f_{m+1},
\qquad
(\mathbf H_i^{\mathrm L}+\mathbf H_i^{\mathrm R})\one=\one,
\end{equation}
where $\mathbf H_i^{\mathrm L},\mathbf H_i^{\mathrm R}\geq0$ are the exit-probability matrices of the auxiliary chain from \cref{subsec:chain}, which are defined by
\[
(\mathbf H_i^{\mathrm L})_{w,v}
=\PP_{(i,w)}\bigl(Z_\zeta=(0,v)\bigr),\qquad
(\mathbf H_i^{\mathrm R})_{w,v}
=\PP_{(i,w)}\bigl(Z_\zeta=(m+1,v)\bigr),
\quad w,v\in\Om_M.
\]
\item For all $p,q\geq0$ with $p+q=1$, the long-range swap model is coordinate-Bethe-ansatz integrable in the sense of \cref{def:cba}.
\end{enumerate}
\end{theorem}

The October 2026 Lean file \href{https://github.com/the-omega-institute/trureturing/blob/0bb02e9e3cb57c4034c5762c079e498b20f8b64a/D5/S3/StatisticalMechanics/LongRangeSwap/LeeReductionInvertibility.lean}{\texttt{LeeReductionInvertibility.lean}} contains a proof of the pivot assertion in \cref{thm:full}(i). Its theorem \texttt{result} states that $\A_k$ is invertible on the full word space $V$ for every admissible block and every $\mu\in[0,1]^N$. Since each pivot preserves composition, its restriction to each finite-dimensional sector $V_M$ is injective and hence invertible.

\Cref{thm:full} applies to parameter vectors with any combination of endpoint and interior coordinates; in particular, we do not need any limiting argument from the open cube. We will prove all three parts of the theorem in \cref{sec:killed}. For part~(iii), we will combine the unrestricted reduction result in part~(i) with the previously established scattering relations and the reduction principle from \cite{LeeJSTAT2026}.

\subsection{The Statistic Determining the Spectrum}

We will express the spectrum of $\X_k$ in terms of a scalar recurrence and a statistic of the active subword. Define
\begin{equation}\label{eq:F}
F_0(t)=0,\qquad
F_\ell(t)=\frac{t}{1-F_{\ell-1}(t)},
\qquad 0\leq t\leq\tfrac14,\quad \ell\geq1,
\end{equation}
and let $\alpha_a=\mu_a\lambda_a\in[0,\tfrac14]$. The first few of these functions are
\[
F_1(t)=t,\qquad
F_2(t)=\frac{t}{1-t},\qquad
F_3(t)=\frac{t(1-t)}{1-2t}.
\]
The recursion is well defined on $[0,1/4]$ (i.e., all of the denominators are positive), and
\[
F_\ell(1/4)=\frac{\ell}{2(\ell+1)};
\]
see \cref{lem:F}.

Fix an admissible block $(j,k)$. Given a word $w$, we write its active subword as
\[
u=(u_1,\ldots,u_{k+2})=(w_j,\ldots,w_{j+k+1}).
\]
If $u_{k+1}=u_{k+2}=a$, then we let $h_a(u)$ be the number of copies of $a$ in $u$ that lie strictly after the last letter smaller than $a$; if there is no letter smaller than $a$, then we let $h_a(u)$ be the total number of copies of $a$ in $u$. Define
\begin{equation}\label{eq:d}
d_k(w)=
\begin{cases}
F_{h_a(u)-2}(\alpha_a),&u_{k+1}=u_{k+2}=a,\\
0,&u_{k+1}\ne u_{k+2},
\end{cases}
\end{equation}
where (as with $\X_k$) we suppress the dependence on $j$. Whenever we use $h_a(u)$, the last two letters of $u$ are equal to $a$ and are both counted. Therefore, $2\leq h_a(u)\leq k+2$, so the index of $F$ in \eqref{eq:d} lies between $0$ and $k$. Note that the statistic depends only on the active subword; copies of $a$ among the spectator letters are not counted.

\begin{example}\label[example]{ex:statistic}
Let $k=2$, and suppose the active subword of $w$ is $u=2322$. The last two letters are equal to $a=2$, and no letter of $u$ is smaller than $2$. Hence, $h_2(u)=3$, so $d_2(w)=F_1(\alpha_2)=\alpha_2$. If instead $u=2122$, then the letter $1$ cuts off the first $2$, so $h_2(u)=2$ and $d_2(w)=F_0(\alpha_2)=0$. In general, larger letters do not interrupt the count, whereas the last smaller letter cuts off all preceding copies of $a$. This is why the statistic counts copies of $a$ rather than consecutive runs of equal letters. We will give a probabilistic interpretation of the statistic in \cref{subsec:gambler}.
\end{example}

\subsection{Exact Spectra and Sharp Estimates}

\begin{theorem}\label{thm:spectrum}
Let $(j,k)$ be an admissible block, and let $\mu\in[0,1]^N$. On $V=\realR^{\Om}$, the matrix $\X_k$ from \eqref{eq:intro-recursion} decomposes as
\begin{equation}\label{eq:DR}
\X_k=\D_k+\mathbf Q_k,\qquad
\D_k=\diag(d_k(w)),\qquad \mathbf Q_k\geq0,
\end{equation}
where $\mathbf Q_k$ has zero diagonal and
\begin{equation}\label{eq:zero-target}
(\mathbf Q_k)_{w,v}>0
\ \Longrightarrow\ v_{j+k}<v_{j+k+1}
\ \Longrightarrow\
\text{the row of $\X_k$ indexed by $v$ vanishes}
\end{equation}
for all $w,v\in\Om$. In particular, $\mathbf Q_k\D_k=\mathbf Q_k^2=0$. For every composition $M$, we have
\begin{equation}\label{eq:charpoly}
\det(z\Id-\X_k|_{V_M})
=\prod_{w\in\Om_M}(z-d_k(w)).
\end{equation}
Consequently, the eigenvalues of $\X_k|_{V_M}$ and $\A_k|_{V_M}$, counted with algebraic multiplicity, are the numbers $d_k(w)$ and $1-d_k(w)$, respectively, for $w\in\Om_M$. Moreover,
\begin{equation}\label{eq:composition-rho}
\rho(\X_k|_{V_M})
=\max_{1\leq a\leq N}
F_{\min\{k,(M_a-2)_+\}}(\alpha_a),
\end{equation}
where $(x)_+=\max\{x,0\}$. On the full space $V$, we have
\begin{equation}\label{eq:full-rho}
\rho(\X_k)=\max_{1\leq a\leq N}F_k(\alpha_a)
\leq F_k(\tfrac14)
=\frac{k}{2(k+1)}=:b_k.
\end{equation}
Equality holds in the last inequality if and only if $\mu_a=1/2$ for at least one species $a$; in this case, any word whose active subword consists entirely of copies of $a$ realizes the diagonal entry $b_k$.
\end{theorem}

\begin{theorem}\label{thm:norms}
Let $(j,k)$ be an admissible block, and let $\mu\in[0,1]^N$. On $V=\realR^{\Om}$ and on every composition sector $V_M$, we have
\begin{equation}\label{eq:norms}
\norminf{\X_k}\leq1,\qquad
\norminf{\A_k^{-1}}\leq2.
\end{equation}
The constants in~\eqref{eq:norms} are optimal uniformly over models with at least two species, even for fixed $k$. More precisely, on the full space $V$, equality holds in both bounds for every parameter vector if $N\geq3$; when $N=2$, equality holds in both bounds whenever $\mu_1=0$.

For every integer $s\geq2$, we have
\begin{equation}\label{eq:powers-bound}
\norminf{\X_k^s}
\leq\tfrac14 b_k^{s-2}\leq2^{-s}.
\end{equation}
On a monochromatic sector with $M_a=n$ (in particular, in a single-species system), we have the sharper estimates
\begin{equation}\label{eq:one-species-norms}
\norminf{\X_k}\leq\frac{k}{2(k+1)},\qquad
\norminf{\A_k^{-1}}\leq\frac{2(k+1)}{k+2}.
\end{equation}
Equality holds in either of these two bounds if and only if $\mu_a=1/2$.
\end{theorem}

Note that \cref{thm:spectrum,thm:norms} concern the return operators, not the generator of the particle process. These theorems also show that spectral information and norm information can be quite different; for example, $\X_k$ can have spectral radius $0$ and norm $1$ (\cref{rem:rho-norm}). In such cases, we cannot use the usual geometric-series bound
\[
\norminf{(\Id-\X_k)^{-1}}
\leq\frac{1}{1-\norminf{\X_k}},
\]
since it requires $\norminf{\X_k}<1$. Replacing the norm with the spectral radius does not give a valid bound in general either. Our proof of $\norminf{\A_k^{-1}}\leq2$ instead uses the exact formula~\eqref{eq:powers} for $\A_k^{-1}$, together with the estimates on return probabilities that bound the row sums in~\eqref{eq:inverse-row}.

\section{The Killed Chain and General Invertibility}\label{sec:killed}

Fix $1\leq m\leq n-1$ and an interval of $m+1$ consecutive word positions, relabeled as $1,\ldots,m+1$ as in \cref{subsec:block}. Throughout this section, we consider the auxiliary chain from \cref{subsec:chain} for this block. We first show that the chain is killed almost surely from every interior state; in fact, we prove a geometric tail bound that does not depend on the interpolation parameters. We will then deduce that $\T_m$ and every pivot in \eqref{eq:intro-recursion} are invertible.

\subsection{The Carrier and Its Background}\label{subsec:carrier}

For an interior state $z=(i,w)$, we call $c(z)=\min\{w_i,w_{i+1}\}$ the \dfn{carrier} of $z$. The \dfn{background} of $z$, denoted $\beta(z)$, is the word of length $n-1$ obtained from $w$ by deleting one letter equal to $c(z)$ from the active pair; if $w_i=w_{i+1}$, then either deletion gives the same word. We say a step from $(i,w)$ to $(i-1,s_iw)$ \dfn{travels left}, and we say a step from $(i,w)$ to $(i+1,s_iw)$ \dfn{travels right}. If an interior state is reached by a step, then its \dfn{direction of travel} is the direction of that step, and its \dfn{newly encountered letter} is the letter in the position that has just entered the active pair. By \eqref{eq:chain}, this is the left letter of the active pair after a step traveling left and the right letter after a step traveling right.

\begin{lemma}\label[lemma]{lem:carrier}
Let $z=(i,w)$ be an interior state, let $z'=(i',w')$ be an interior state that can be reached from $z$ in one step with positive probability, and let $b$ be the newly encountered letter of $z'$.
\begin{enumerate}[\normalfont(i)]
\item We have $c(z')=\min\{c(z),b\}$. In particular, $c(z')\leq c(z)$, and this inequality is strict if and only if $b<c(z)$.
\item If $c(z')=c(z)$, then $\beta(z')=\beta(z)$.
\item If $w_i\neq w_{i+1}$, then the step from $z$ is forced: the marker moves to the side of the larger letter, and the carrier moves with it into the new active pair. In particular, if $z$ was itself reached by a step and its newly encountered letter is larger than $c(z)$, then the step from $z$ continues in the direction of travel.
\item If $w_i=w_{i+1}=c$, then $s_iw=w$; in this case, the marker goes left with probability $\mu_c$ and right with probability $\lambda_c$.
\end{enumerate}
\end{lemma}

\begin{proof}
Suppose first that $w_i>w_{i+1}$. Then $\pL(w_i,w_{i+1})=1$, so the chain steps left, and the new active pair is $(w_{i-1},w_{i+1})=(b,c(z))$. Similarly, if $w_i<w_{i+1}$, then $\pR(w_i,w_{i+1})=1$, so the chain steps right, and the new active pair is $(w_i,w_{i+2})=(c(z),b)$. Either way, the marker moves to the side where the larger letter was, and the carrier comes along with it. Finally, suppose $w_i=w_{i+1}=c$. Then $s_iw=w$. By \eqref{eq:weights}, the chain steps left with probability $\mu_c$ and right with probability $\lambda_c$; the new active pair is $(b,c)$ in the first case and $(c,b)$ in the second. We have now proved (iv) and the first part of (iii), and we have seen that $c(z')=\min\{c(z),b\}$ in every case, which is (i). To prove the second assertion of (iii), suppose $z$ was reached by a step and its newly encountered letter is larger than $c(z)$. This letter lies on the side of the active pair toward which the marker has just moved, so the forced step from $z$ continues in the direction of travel.

To prove (ii), suppose $b\geq c(z)$. Delete the carrier from the active pair of $w$, and delete the transported copy of the carrier from the active pair of $w'$. The step swapped the carrier with one of its neighbors and changed nothing else, so these two deletions leave the same letters in the same order. If an active pair is $cc$, then either deletion gives the same word, so the background is unambiguous. Hence, $\beta(z')=\beta(z)$. (The descriptions of the direction and transition weight also apply to a killing step, but the carrier and background are defined only at interior states.)
\end{proof}

A \dfn{phase} of a path is a maximal stretch of interior states on which the carrier does not change. Each step of the path (killing steps included) is assigned to the phase that contains the state where the step begins. \Cref{lem:carrier}(i) tells us that the carrier drops strictly every time we pass from one phase to the next.

\begin{lemma}\label[lemma]{lem:routing}
For each interior state, consider the following deterministic route: whenever the active pair consists of two different letters, take the forced move; whenever the active pair is $aa$ for some species $a$, step left if $\mu_a\geq1/2$ and step right if $\mu_a<1/2$. Starting from any interior state, this route is killed after at most
\begin{equation}\label{eq:L}
\Lambda=2Nm
\end{equation}
steps, and the chain follows the route with probability at least $2^{-\Lambda}$.
\end{lemma}

\begin{proof}
Fix a phase of the route, and let $c$ be its carrier. The direction that the route prescribes at the equal pair $cc$ will be called the \dfn{preferred direction} of the phase. Each state in the phase other than the first one was reached via a step assigned to the phase, so \cref{lem:carrier}(i) tells us that its newly encountered letter is at least $c$. If this letter is larger than $c$, then the next step continues in the direction of travel by \cref{lem:carrier}(iii); if it equals $c$, then the next step goes in the preferred direction. Hence, the direction of the steps assigned to the phase can only change to the preferred direction, and it can do so at most once. This means that these steps form at most two monotone runs. (The direction of the first step of a phase is determined by the first state alone; it need not agree with the direction in which that state was reached.) A monotone run contains at most $m$ steps because each step moves the marker by one level and the interior levels are $1,\ldots,m$. So at most $2m$ steps belong to each phase, and the last such step either kills the chain or moves it to a state whose carrier is smaller. As the carrier takes values in $[N]$ and strictly decreases from one phase to the next, there are at most $N$ phases, and the route is killed within $2Nm=\Lambda$ steps. Forced steps have probability $1$, while a step chosen at an equal pair $aa$ (possibly the final step into the killing boundary) has probability $\max\{\mu_a,\lambda_a\}\geq1/2$. Multiplying these probabilities over at most $\Lambda$ steps, we find that the chain follows the route with probability at least $2^{-\Lambda}$.
\end{proof}

\begin{proposition}\label[proposition]{prop:green}
Let $\Lambda=2Nm$ be as in \eqref{eq:L}. Then
\begin{equation}\label{eq:absorption}
\norminf{\Pmat_m^\Lambda}\leq1-2^{-\Lambda},\qquad
\rho(\Pmat_m)\leq(1-2^{-\Lambda})^{1/\Lambda}<1.
\end{equation}
For every integer $r\geq0$, the killing time satisfies
\begin{equation}\label{eq:survival-tail}
\sup_{z\in\{1,\ldots,m\}\times\Om_M}
\PP_z(\zeta>r\Lambda)\leq(1-2^{-\Lambda})^r.
\end{equation}
In particular, $\zeta<\infty$ almost surely from every interior state, $\T_m$ is invertible, and
\begin{equation}\label{eq:green}
\T_m^{-1}=\sum_{r\geq0}\Pmat_m^r\geq0
\end{equation}
entrywise. For interior states $z$ and $z'$, the corresponding entry of this inverse is the expected number of visits to $z'$ before the chain is killed:
\begin{equation}\label{eq:occupation}
(\T_m^{-1})_{z,z'}
=\EE_z\!\left[\sum_{r=0}^{\zeta-1}\mathbf1_{\{Z_r=z'\}}\right].
\end{equation}
\end{proposition}

\begin{proof}
The row sum of $\Pmat_m^\Lambda$ at an interior state $z$ is the probability $\PP_z(\zeta>\Lambda)$ that the chain survives for $\Lambda$ steps starting from $z$. \Cref{lem:routing} provides an event of probability at least $2^{-\Lambda}$ on which the chain is killed within $\Lambda$ steps, so this row sum is at most $1-2^{-\Lambda}$. By the Markov property, the probability of surviving for $r\Lambda$ steps is at most $(1-2^{-\Lambda})^r$. Hence, $\zeta<\infty$ almost surely, and the survival probabilities decay geometrically. The spectral-radius inequality follows from the fact that $\rho(\Pmat_m)^\Lambda=\rho(\Pmat_m^\Lambda)\leq\norminf{\Pmat_m^\Lambda}$. Therefore, the Neumann series converges, and it yields \eqref{eq:green}. Finally, $(\Pmat_m^r)_{z,z'}=\PP_z(Z_r=z')$ for interior states $z$ and $z'$, so summing over $r\geq0$ gives \eqref{eq:occupation}.
\end{proof}

\begin{proof}[Proof of \cref{lem:physical}]
Until a particle leaves the interval, both the occupied interval and its multiset of particles remain fixed. At the doubly occupied site, place the incoming particle on the side from which it arrived and put the marker between the two particles. Write $ab$ for the ordered pair of species there. A resolution swaps the two letters. If $a<b$, the particle of species $a$ moves right, and if $a>b$, the particle of species $b$ moves left, in either case regardless of the direction of arrival. If $a=b$, the outgoing direction is right with probability $\mu_a$ (a pass for a rightward arrival and an exchange for a leftward arrival) and left with probability $\lambda_a$.

With the same ordering at each new encounter, the hidden states thus follow \eqref{eq:chain} with $\mu_a$ and $\lambda_a$ interchanged for every species. Killing corresponds to reaching an empty site. Relabeling the $r$ species in the interval in increasing order preserves the comparison rule, and the particles outside the interval play no role. Hence \cref{prop:green} applies with $\Lambda=2rm$ and gives the claimed bound.
\end{proof}

The estimate \eqref{eq:absorption} is explicit, but it is far from sharp. The sharp bound \eqref{eq:full-rho} concerns a different object, namely, the terminal first-return operator; we make no claims here about sharp absorption times.

\subsection{Schur Complements and First Returns}\label{subsec:schur}

For $1\leq m'\leq m$, consider the leading subchain on the levels $1,\ldots,m'$, which is killed at $0$ and $m'+1$ and which lives on the \emph{same} word space as the full chain. The interior transition matrix of this subchain is $\Pmat_{m'}$, the leading $m'\times m'$ block submatrix of $\Pmat_m$; accordingly, $\T_{m'}=\Id-\Pmat_{m'}$ is the leading block submatrix of $\T_m$ of the same size (compare \cref{subsec:block}). In the subchain, only the first $m'+1$ letters of the block are active, and all other letters behave like spectators. Note that \cref{prop:green} applies to the subchain if we replace $\Lambda$ by $2Nm'$. Given a matrix $\mathbf C$ that acts on $V_M^{\oplus m'}$, let $(\mathbf C)_{i,i'}$ denote the block of $\mathbf C$ in row level $i$ and column level $i'$.

\begin{proposition}\label[proposition]{prop:pivots}
The pivots $\A_0,\ldots,\A_{m-1}$ of \eqref{eq:intro-recursion} are well defined and invertible. For $0\leq k\leq m-1$ and $m'=k+1$, we have
\begin{equation}\label{eq:bottom-green}
(\T_{m'}^{-1})_{m',m'}=\A_k^{-1}.
\end{equation}
Moreover, if $m=k+1\geq2$, then $\X_k$ is the first-return kernel to level $m$; that is, if we let $\tau_m^+=\inf\{r\geq1:\ Z_r\in\{m\}\times\Om_M\}$, then
\begin{equation}\label{eq:first-return-def}
(\X_k)_{w,v}=\PP_{(m,w)}\bigl(\tau_m^+<\zeta,\ Z_{\tau_m^+}=(m,v)\bigr),
\qquad w,v\in\Om_M.
\end{equation}
\end{proposition}

\begin{proof}
We prove the first two assertions by induction on $m'$. When $m'=1$, we have $\T_1=\Id$ and $\A_0=\Id$. Now let $2\leq m'\leq m$, and suppose that $\A_0,\ldots,\A_{m'-2}$ are well defined and invertible and that $(\T_{m'-1}^{-1})_{m'-1,m'-1}=\A_{m'-2}^{-1}$. In $\T_{m'}$, the leading block is $\T_{m'-1}$, the last diagonal block is $\Id$, and the only other possibly nonzero blocks in the last column and the last row are $-\Bp_{m'-1}$ (in row level $m'-1$) and $-\B_{m'}$ (in column level $m'-1$). Therefore, the Schur complement of $\T_{m'-1}$ in $\T_{m'}$ is
\[
\Id-\B_{m'}(\T_{m'-1}^{-1})_{m'-1,m'-1}\Bp_{m'-1}
=\Id-\B_{m'}\A_{m'-2}^{-1}\Bp_{m'-1}=\A_{m'-1}.
\]
\Cref{prop:green} tells us that $\T_{m'}$ and $\T_{m'-1}$ are both invertible. Hence, this Schur complement is invertible, and its inverse is the last diagonal block of $\T_{m'}^{-1}$. This completes the induction and proves \eqref{eq:bottom-green}.

Now suppose $m=k+1\geq2$. Starting at level $m$, a path that returns to level $m$ at a positive time before being killed must first step left, using $\B_m$. It then stays in the levels $1,\ldots,m-1$ for some number of steps before finally stepping right from level $m-1$ to level $m$, using $\Bp_{m-1}$. Summing over these paths yields
\begin{equation}\label{eq:first-return}
\B_m(\T_{m-1}^{-1})_{m-1,m-1}\Bp_{m-1}
=\B_m\A_{m-2}^{-1}\Bp_{m-1}=\X_{m-1},
\end{equation}
where, by \eqref{eq:occupation} and \eqref{eq:bottom-green}, the entries of the middle factor are the expected numbers of visits to the states of level $m-1$ before the subchain on the levels $1,\ldots,m-1$ is killed at one of its boundaries $0$ and $m$. Since that subchain is killed upon reaching level $m$, the return that we count is the first one; this proves \eqref{eq:first-return-def}. When $m=2$, the middle factor is simply $\A_0^{-1}=\Id$.
\end{proof}

\begin{remark}\label[remark]{rem:circularity}
We proved absorption before interpreting $\X_k$ via \eqref{eq:first-return}, so the inverse appearing in the recursive definition of $\X_k$ is already known to exist. In particular, we do not use the spectral analysis in the next section to justify the recursive definition of $\X_k$.
\end{remark}

\begin{remark}\label[remark]{rem:qbd}
The auxiliary chain is a finite quasi-birth-and-death process with level-dependent transition blocks, where the level is the marker position. In the terminology of matrix-analytic methods \cite{Latouche-Ramaswami}, the \emph{phase} is the species word. This use of the term differs from our definition in \cref{subsec:carrier}. Several parts of the argument above are standard in that setting. For instance, under almost-sure killing, $\T_m^{-1}$ is the fundamental matrix of the chain \cite{Kemeny-Snell}. Numerical methods for finite birth-and-death models in Markovian environments were developed by Gaver, Jacobs, and Latouche \cite{Gaver-Jacobs-Latouche}, and \cite[Chapter~10]{Latouche-Ramaswami} discusses block elimination for finite QBDs. Meyer's stochastic complementation \cite[Section~3]{Meyer-1989} relates elimination to the transition kernels of censored chains. In our setting, censoring keeps the possibility of killing, so our return kernels are substochastic.

What is specific to our model is the proof of almost-sure killing on the whole closed parameter cube with explicit uniform bounds, as well as the computation of the complete spectra and the sharp uniform norm bounds in \cref{thm:spectrum,thm:norms}. These results rely on the particular transition rules \eqref{eq:row-action}.
\end{remark}

\subsection{Exit Probabilities and Integrability}

Let us return to the exit-probability matrices $\mathbf H_i^{\mathrm L}$ and $\mathbf H_i^{\mathrm R}$ from \cref{thm:full}(ii). Recall that
\begin{align}\label{eq:hitting}
(\mathbf H_i^{\mathrm L})_{w,v}
&=\PP_{(i,w)}\bigl(Z_\zeta=(0,v)\bigr),\notag\\
(\mathbf H_i^{\mathrm R})_{w,v}
&=\PP_{(i,w)}\bigl(Z_\zeta=(m+1,v)\bigr).
\end{align}
It will be convenient to use these definitions for all $0\leq i\leq m+1$. When the chain starts at an absorbing state, we have $\zeta=0$, so
\begin{equation}\label{eq:hitting-boundary}
\mathbf H_0^{\mathrm L}=\Id,\quad \mathbf H_0^{\mathrm R}=0,\qquad
\mathbf H_{m+1}^{\mathrm L}=0,\quad \mathbf H_{m+1}^{\mathrm R}=\Id.
\end{equation}

\begin{proof}[Proof of \cref{thm:full}\textup{(i)--(ii)}]
Part~(i) follows from \cref{prop:green,prop:pivots}, applied to every interval of $m+1$ consecutive word positions. To prove part~(ii), let $1\leq i\leq m$, and condition on the first step of the chain started at $(i,w)$. By \eqref{eq:chain}, this step leads to $(i-1,s_iw)$ with probability $\pL(w_i,w_{i+1})$ and to $(i+1,s_iw)$ with probability $\pR(w_i,w_{i+1})$. It follows from \eqref{eq:row-action} that
\[
\mathbf H_i^{\mathrm L}=\B_i\mathbf H_{i-1}^{\mathrm L}
+\Bp_i\mathbf H_{i+1}^{\mathrm L},\qquad
\mathbf H_i^{\mathrm R}=\B_i\mathbf H_{i-1}^{\mathrm R}
+\Bp_i\mathbf H_{i+1}^{\mathrm R}.
\]
Hence, the vectors $f_i=\mathbf H_i^{\mathrm L}f_0+\mathbf H_i^{\mathrm R}f_{m+1}$ for $0\leq i\leq m+1$ satisfy \eqref{eq:system}, and by \eqref{eq:hitting-boundary}, they take the prescribed values at $i=0$ and $i=m+1$. Since $\T_m$ is invertible, this solution is unique. Both matrices in \eqref{eq:hitting} are nonnegative, and almost-sure absorption (\cref{prop:green}) gives $(\mathbf H_i^{\mathrm L}+\mathbf H_i^{\mathrm R})\one=\one$.
\end{proof}

Thus, each coordinate of a hidden value $f_i$ is a convex combination of coordinates of $f_0$ and $f_{m+1}$. In particular, nonnegative boundary data give nonnegative hidden values, and if $f_0$ and $f_{m+1}$ are equal to the same constant function, then so is every $f_i$. One can view this as a maximum principle for the collision system. (Keep in mind that $(\mathbf H_i^{\mathrm L}+\mathbf H_i^{\mathrm R})\one=\one$ is a statement about row sums in the auxiliary-chain convention of \cref{rem:convention}.)

\begin{proof}[Proof of \cref{thm:full}\textup{(iii)}]
Part~(i) gives (R1) for every finite composition and every $\mu\in[0,1]^N$. In particular, it proves invertibility at every step of the recursion in \cite[Eq.~(28)]{LeeJSTAT2026}. Since (R2) holds by \cref{subsec:criterion}, the reduction principle of \cite[Proposition~2.2]{LeeJSTAT2026} gives coordinate-Bethe-ansatz integrability. The same boundary relation applies to both jump directions, so the argument covers all $p,q\geq0$ with $p+q=1$.
\end{proof}

\begin{example}\label[example]{ex:physical-exit}
To illustrate the interchange of $\mu$ and $\lambda$ in the proof of \cref{lem:physical}, we return to \cref{fig:encounter}. The leftmost $2$ in $2321$ attempts to move right at rate $p$. It passes the $3$ and, with probability $\mu_2$, passes the other $2$ as well. It then swaps with the $1$, so the transition $2321\to1322$ has rate $p\mu_2$.

To recover this rate from \eqref{eq:free}, start with $1322$ on the same four consecutive sites. The term $pT_4^-U$ shifts the fourth coordinate one step to the left, giving $\Gamma_3$ with $m=3$. The auxiliary chain \eqref{eq:chain} starts at $(3,1322)$. The probability $\mu_2$ of a \emph{rightward} pass in the physical cascade is now the probability of a \emph{left} step at the equal pair. Four forced steps complete the path
\[
(3,1322)\xrightarrow{\mu_2}(2,1322)\longrightarrow(1,1232)
\longrightarrow(2,2132)\longrightarrow(3,2312)\longrightarrow(4,2321).
\]
With probability $\lambda_2$, the chain instead steps right and exits immediately at $(4,1322)$. Thus $p(\mathbf H_3^{\mathrm R})_{1322,2321}=p\mu_2$.
\end{example}

\section{First Returns and the Exact Spectrum}\label{sec:spectrum}

Throughout this section, we fix an admissible block $(j,k)$, set $m=k+1$, and relabel the positions of the active block as $1,\ldots,m+1$, as in \cref{subsec:block}. We call $m$ the \dfn{terminal level}, and we call $(w_m,w_{m+1})$ the \dfn{terminal pair} of a word $w$; in the original indexing, these are the letters $w_{j+k},w_{j+k+1}$. By \cref{prop:pivots}, $\X_k$ is the first-return kernel to the terminal level of the auxiliary chain with $m$ levels. We will use first-return paths to show that $\X_k$ is triangular, and we will compute its diagonal entries using an embedded gambler's-ruin walk.

\subsection{Elementary Bounds for the Scalar Recurrence}\label{subsec:scalar}

\begin{lemma}\label[lemma]{lem:F}
The functions $F_\ell$ in \eqref{eq:F} are well defined on $[0,1/4]$; that is, all of the denominators in \eqref{eq:F} are positive on this interval. These functions are nondecreasing in their argument and in their index, and they are strictly increasing in their argument when $\ell\geq1$. Moreover,
\begin{equation}\label{eq:F-bounds}
0\leq F_\ell(t)\leq F_\ell(1/4)=\frac{\ell}{2(\ell+1)}<\frac12 .
\end{equation}
If $\eta,\theta\geq0$ and $\eta+\theta=1$, then
\begin{equation}\label{eq:F-min}
F_\ell(\eta\theta)\leq\min\{\eta,\theta\}.
\end{equation}
\end{lemma}

\begin{proof}
The map $(t,x)\mapsto t/(1-x)$ is nondecreasing in each argument for $t\geq0$ and $0\leq x<1$. Let $\ell\geq1$, and suppose $F_{\ell-1}$ is well defined, nonnegative, and nondecreasing on $[0,1/4]$, with $F_{\ell-1}(1/4)=(\ell-1)/(2\ell)$; this holds when $\ell=1$ because $F_0=0$. Since $(\ell-1)/(2\ell)<1/2$, the denominator of $F_\ell(t)=t/(1-F_{\ell-1}(t))$ is positive on $[0,1/4]$. Therefore, $F_\ell$ is nonnegative and nondecreasing on $[0,1/4]$, and
\[
F_\ell(1/4)=\frac{1/4}{1-\frac{\ell-1}{2\ell}}=\frac{\ell}{2(\ell+1)}<\frac12 .
\]
Moreover, $F_\ell$ is strictly increasing because $t/(1-x)$ is strictly increasing in $t$ for each fixed $x<1$ and $F_{\ell-1}$ is nondecreasing. By induction, this proves well-definedness, monotonicity in the argument, and \eqref{eq:F-bounds}. Monotonicity in the index also follows by induction: we have $F_1\geq F_0=0$, and if $F_\ell\geq F_{\ell-1}$, then $F_{\ell+1}=t/(1-F_\ell)\geq t/(1-F_{\ell-1})=F_\ell$.

To prove \eqref{eq:F-min}, let $\underline\eta=\min\{\eta,\theta\}$ and $\overline\eta=\max\{\eta,\theta\}$, so that $\eta\theta=\underline\eta\,\overline\eta\leq1/4$ and $1-\underline\eta=\overline\eta\geq1/2$. The inequality holds when $\ell=0$. If $F_{\ell-1}(\eta\theta)\leq\underline\eta$, then
\[
F_\ell(\eta\theta)=\frac{\eta\theta}{1-F_{\ell-1}(\eta\theta)}
\leq\frac{\eta\theta}{1-\underline\eta}
=\frac{\underline\eta\,\overline\eta}{\overline\eta}=\underline\eta ,
\]
so the desired result follows by induction.
\end{proof}

\subsection{Nontrivial Word Changes End at Zero Rows}\label{subsec:zero-row}

\begin{lemma}\label[lemma]{lem:no-cycles}
Let $w,v\in\Om_M$.
\begin{enumerate}[\normalfont(i)]
\item If $w_m<w_{m+1}$, then the row of $\X_k$ indexed by $w$ vanishes.
\item If $(\X_k)_{w,v}>0$ and $v\neq w$, then $v_m<v_{m+1}$; hence, the row of $\X_k$ indexed by $v$ vanishes by (i).
\item If $(\X_k)_{w,w}>0$, then $w_m=w_{m+1}=:a$. Moreover, along every path contributing to this return, the carrier is equal to $a$ at every state; consequently, the background is the same at every state of such a path by \cref{lem:carrier}(ii).
\end{enumerate}
\end{lemma}

\begin{proof}
(i) If the terminal pair is increasing, then $\pL(w_m,w_{m+1})=0$, so the first step is forced to the right, and the chain is killed at level $m+1$. Thus, no return occurs.

(ii) and (iii) Consider a path of positive probability from $(m,w)$ that returns to level $m$ for the first time at a word $v$, and let $(a,b)=(w_m,w_{m+1})$. The first step of this path must travel left, so $\pL(a,b)>0$ and $a\geq b$. After this step, the letter in position $m+1$ is $a$, and it stays there until the return because the steps taken at the levels $1,\ldots,m-1$ only swap letters in positions at most $m$. The state reached by the first step has active pair $(w_{m-1},b)$, so its carrier is at most $b$; by \cref{lem:carrier}(i), the carrier cannot increase along the path. Consider the state immediately preceding the final step, which travels right from level $m-1$ to level $m$. Write $(c,c')$ for its active pair. Since $\pR(c,c')>0$, we have $c\leq c'$; hence, its carrier is $c$, and $c\leq b$. The final step moves $c$ into position $m$, so the terminal pair of $v$ is $(c,a)$, and
\begin{equation}\label{eq:carrier-order}
c\leq b\leq a.
\end{equation}
If $c<a$, then the terminal pair of $v$ is strictly increasing; in particular, $v\neq w$ because the terminal pair $(a,b)$ of $w$ satisfies $a\geq b$. If $c=a$, then all three values in \eqref{eq:carrier-order} are equal. In this case, $w$ has terminal pair $aa$, the carrier is equal to $a$ at every state of the path (including the two endpoints), and \cref{lem:carrier}(ii) tells us that the background is the same at every state. Inserting $a$ immediately before the final active letter of this common background recovers both $w$ and $v$ (with all spectator letters unchanged), so $v=w$. Consequently, $v\neq w$ forces $c<a$, which proves (ii), and a diagonal return forces $c=a$, which proves (iii).
\end{proof}

Let $\D_k$ be the diagonal part of $\X_k$, and let $\mathbf Q_k=\X_k-\D_k$. By \eqref{eq:first-return-def}, the entries of $\X_k$ are probabilities, so $\mathbf Q_k\geq0$. If $(\mathbf Q_k)_{w,v}>0$, then the row of $\X_k$ indexed by $v$ vanishes by \cref{lem:no-cycles}(ii); in particular, $(\D_k)_{v,v}=0$, and the row of $\mathbf Q_k$ indexed by $v$ vanishes. Hence, $\mathbf Q_k\D_k=\mathbf Q_k^2=0$. Let us order the basis so that the words with a nonincreasing terminal pair come first and the words with an increasing terminal pair come last. In this basis, we have
\begin{equation}\label{eq:triangular}
\X_k=\begin{pmatrix}\D_*&\mathbf Q_*\\0&0\end{pmatrix}.
\end{equation}
The lower blocks vanish by \cref{lem:no-cycles}(i), and $\D_*$ is diagonal because every positive off-diagonal entry of $\X_k$ lies in a column indexed by a word with an increasing terminal pair (by \cref{lem:no-cycles}(ii)). Therefore, the eigenvalues of $\X_k$, counted with algebraic multiplicity, are exactly its diagonal entries. Since $\X_k$ preserves compositions, the same is true on every sector $V_M$. (We do not claim, nor do we need, that $\X_k$ is diagonalizable.) By \cref{lem:no-cycles}(iii), the diagonal entries vanish at the words with an unequal terminal pair. It remains to compute the diagonal entries at the words with an equal terminal pair.

\begin{figure}[htbp]
\centering
\begin{tikzpicture}[x=3.45cm,y=1cm,
    word/.style={inner xsep=4pt,inner ysep=4pt,rounded corners=2pt,fill=white},
    diagonal return/.style={swap arrow,swapblue}]
  \foreach \i in {1,2,3,4}{
    \draw[black!22,densely dotted] (\i,.81)--(\i,-2.15);
    \node[font=\small] at (\i,1.07) {$\i$};
  }
  \node[font=\small,anchor=east] at (.76,1.07) {level};
  \node[word,draw=swapblue,fill=swappale] (start) at (3,0) {$122\mid 2$};
  \node[word] (mid) at (2,0) {$12\mid 22$};
  \node[word] (drop) at (1,-.87) {$1\mid 222$};
  \node[word] (forced) at (2,-1.74) {$21\mid 22$};
  \node[word,draw=swaprust,fill=swaprust!6] (other) at (3,-1.74) {$221\mid 2$};
  \node[word] (kill) at (4,0) {$1222\mid$};
  \node[word] (after) at (4,-1.74) {$2221\mid$};
  \draw[diagonal return] (start.west) to[bend right=28] node[swap weight,above] {$\mu_2$} (mid.east);
  \draw[diagonal return] (mid.east) to[bend right=28] node[swap weight,below] {$\lambda_2$} (start.west);
  \draw[swap arrow] (start)--node[swap weight,above] {$\lambda_2$} (kill);
  \draw[swap arrow,swaprust] (mid)--node[swap weight,above left=1pt] {$\mu_2$} (drop);
  \draw[swap arrow,swaprust] (drop)--node[swap weight,below left=1pt] {$1$} (forced);
  \draw[swap arrow,swaprust] (forced)--node[swap weight,above] {$1$} (other);
  \draw[swap arrow,dashed] (other)--node[swap weight,above] {$1$} (after);
\end{tikzpicture}
\caption{First returns from $122\mid 2$. The two-step return preserves the
word. The four-step return ends at $221\mid 2$. The dashed arrow shows
the forced killing step \emph{after} that return.}
\label{fig:returns}
\end{figure}
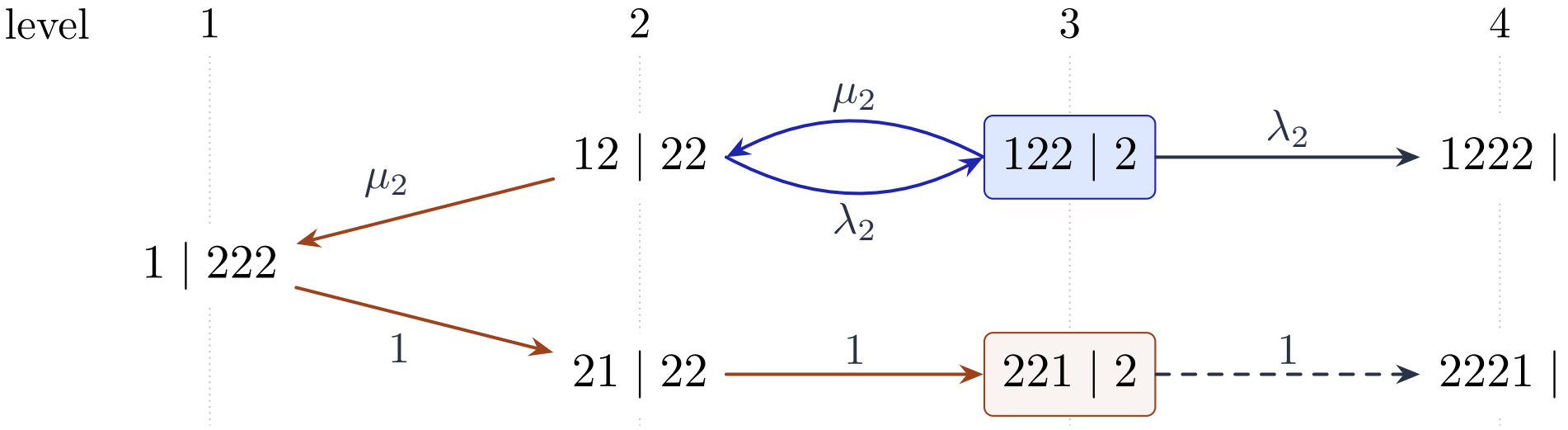

\begin{example}\label[example]{ex:returns}
Let $m=3$, $w=1222$, and $0<\mu_2<1$, with no spectators. \Cref{fig:returns} shows how a single row of $\X_2$ can have both a diagonal and an off-diagonal entry. After two left steps, the carrier drops from $2$ to $1$, and both steps back to level $3$ are forced. Thus, the only nonzero entries in this row are
\[
(\X_2)_{1222,1222}=\mu_2\lambda_2,\qquad
(\X_2)_{1222,2212}=\mu_2^2.
\]
The row indexed by $2212$ vanishes because its terminal pair is $12$.
\end{example}

\subsection{Diagonal Returns and Gambler's Ruin}\label{subsec:gambler}

Fix a word $w$ with terminal pair $aa$, and let $u=w_1\cdots w_{m+1}$ be its active subword. By \cref{lem:no-cycles}(iii), every path contributing to the diagonal entry $(\X_k)_{w,w}$ keeps the carrier equal to $a$ and has a constant background. Let
\[
\beta_1\cdots\beta_m=w_1\cdots w_m
\]
denote the active part of this background, which is obtained from $u$ by deleting its last letter; thus, $\beta_m=a$. Since the spectator letters never change, we omit them. Let $\delta$ be the last index such that $\beta_\delta<a$ (with $\delta=0$ if there is no such index), and let
\[
y_1<y_2<\cdots<y_\kappa=m
\]
be the indices $r$ with $\delta<r\leq m$ and $\beta_r=a$. The statistic $h_a(u)$ from \cref{sec:main} also counts the last letter of $u$, so
\begin{equation}\label{eq:kappa}
\kappa=h_a(u)-1\geq1.
\end{equation}
Let $\eta=\mu_a$ and $\theta=\lambda_a$. We start the chain at $(m,w)$ and stop it at the first positive time at which it is killed, returns to level $m$, or reaches a state whose carrier is smaller than $a$. An interior state on this stopped path (including either endpoint) is called a \dfn{decision state} if its active pair is $aa$. In particular, the initial state is a decision state.

\begin{lemma}\label[lemma]{lem:embedded}
In the setting above, say the chain \dfn{fails} if it is killed at the left boundary or reaches a state whose carrier is smaller than $a$.
\begin{enumerate}[\normalfont(i)]
\item Every decision state before failure has marker level $y_i$ for a unique $i\in\{1,\ldots,\kappa\}$, which we call its \dfn{index}; moreover, the decision state is determined by its index. The initial state $(m,w)$ has index $\kappa$. After the left or right step taken at a decision state, all subsequent steps until the next decision state, failure, or killing at the right boundary are forced.
\item A right step from the initial state leads to killing at level $m+1$. A left step from the initial state, which has probability $\eta$, leads to failure if $\kappa=1$; if $\kappa\geq2$, it is followed by forced steps to the decision state of index $\kappa-1$.
\item Let $\kappa\geq2$, and let $Y$ be the nearest-neighbor walk on $\{0,\ldots,\kappa\}$ with absorbing states $0$ and $\kappa$ and transition probabilities
\[
P(i,i-1)=\eta,\qquad P(i,i+1)=\theta,
\qquad 1\leq i\leq\kappa-1.
\]
Suppose $\eta>0$. Conditional on the initial step being a left step, the sequence of subsequent decision-state indices (with failure recorded as $0$) has the same law as $Y$ started at $\kappa-1$ and stopped at $0$ or $\kappa$. The arrival of $Y$ at $\kappa$ corresponds to the first return of the chain to level $m$, and this return is diagonal.
\item Consequently, $(\X_k)_{w,w}=0$ if $\kappa=1$. If $\kappa\geq2$, then
\begin{equation}\label{eq:gambler}
(\X_k)_{w,w}=\eta\,\PP^Y_{\kappa-1}(\tau_\kappa<\tau_0),
\end{equation}
where $\PP^Y_i$ denotes the law of $Y$ started at $i$, and $\tau_0$ and $\tau_\kappa$ are the hitting times of $0$ and $\kappa$, respectively.
\end{enumerate}
\end{lemma}

\begin{proof}
As long as the carrier is equal to $a$, the background is constant (with active part $\beta_1\cdots\beta_m$) by \cref{lem:carrier}(ii). If the marker is at level $r$ and the last step traveled left, then the active letters of the word are $\beta_1\cdots\beta_r\,a\,\beta_{r+1}\cdots\beta_m$, and the active pair is $(\beta_r,a)$; this description also applies to the initial state, with $r=m$. If the last step traveled right, then the active letters are $\beta_1\cdots\beta_{r-1}\,a\,\beta_r\cdots\beta_m$, and the active pair is $(a,\beta_r)$. When $\beta_r=a$, these two descriptions give the same word. Thus, the decision states are exactly the states at levels $r$ with $\beta_r=a$, and such a state depends only on $r$.

Suppose $\delta\geq1$. Since the marker moves one level at a time, it cannot reach a level in $\{0,\ldots,\delta\}$ without first arriving at level $\delta$ from level $\delta+1$. At that moment, the active pair is $(\beta_\delta,a)$, and $\beta_\delta<a$, so the chain has failed. If $\delta=0$, then reaching level $0$ is the same as being killed at the left boundary, which is a failure by definition. Thus, before failure, the marker stays in $\{\delta+1,\ldots,m\}$. The levels $r$ in this set with $\beta_r=a$ are $y_1,\ldots,y_\kappa$, and $\beta_r>a$ for all other levels $r$ in this set. Now consider a step taken from a decision state. By the second assertion in \cref{lem:carrier}(iii), the subsequent steps continue in the same direction through letters larger than $a$ until the marker reaches the next decision level, the chain fails, or the chain is killed at the right boundary. This proves (i).

Let us now look more closely at the step taken from a decision state. According to \cref{lem:carrier}(iv), it goes left with probability $\eta$ and right with probability $\theta$, independently of the past. If the decision state has index $i\geq2$, then a left step, followed by the forced passage, brings the chain to the decision state of index $i-1$. If the index is $1$, then a left step, together with any ensuing forced steps, brings the marker to level $\delta$ (where the carrier is smaller than $a$) when $\delta\geq1$, or to level $0$ when $\delta=0$; in either case, the chain fails. If the failure is of the first kind, then \cref{lem:no-cycles}(iii) rules out any later diagonal return. If $i\leq\kappa-1$, then a right step followed by any forced steps brings the chain to index $i+1$. The initial state has index $\kappa$ and lies at level $m$. A right step from it kills the chain at level $m+1$, while a left step from it leads to index $\kappa-1$ if $\kappa\geq2$ and to failure if $\kappa=1$. This proves (ii), and it also gives the transition probabilities in (iii). Applying the Markov property of the chain at the successive decision states shows that the sequence of indices evolves as the walk $Y$.

Once the chain leaves level $m$, the only way for it to come back is by a right step from level $m-1$. Before failure, such a step is the same as an arrival at the decision level $y_\kappa=m$, and the word at that moment is $\beta_1\cdots\beta_{m-1}\,a\,\beta_m$, which is $w$ since $\beta_m=a$. Therefore, absorption of $Y$ at $\kappa$ is exactly a diagonal first return, and (iii) follows. In the other direction, \cref{lem:no-cycles}(iii) guarantees that every diagonal first return happens before failure. When $\kappa=1$, neither of the two possible first steps allows a diagonal return. When $\kappa\geq2$ and $\eta>0$, we get \eqref{eq:gambler} by combining the probability $\eta$ of the initial left step with the walk $Y$ started at $\kappa-1$. Finally, when $\eta=0$, the first step kills the chain at the right boundary, so both sides of \eqref{eq:gambler} are $0$. This proves (iv) on the entire closed segment.
\end{proof}

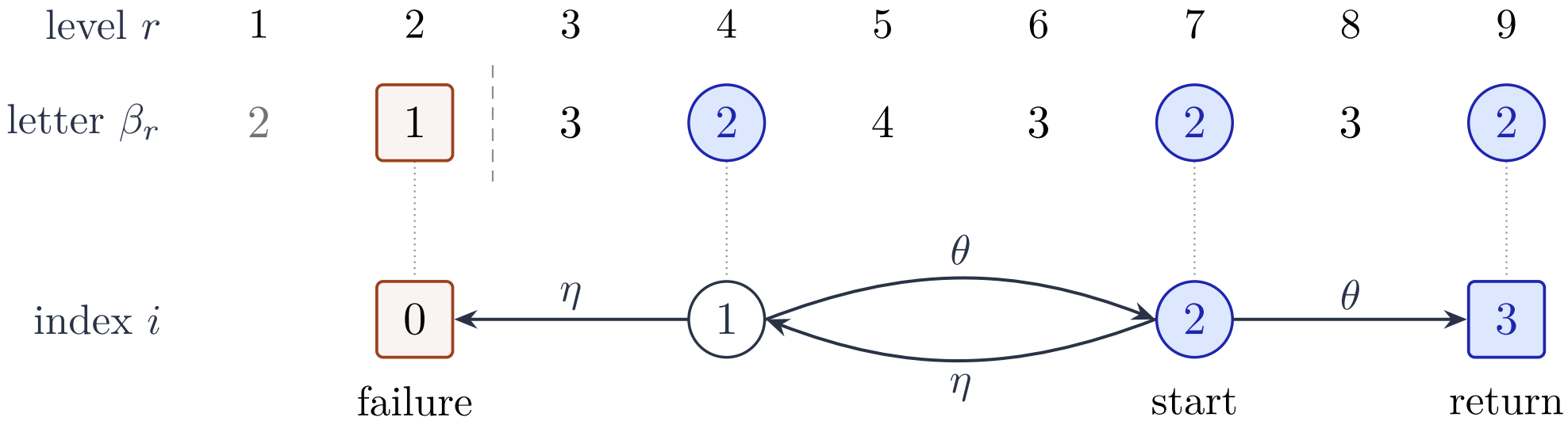
\begin{figure}[htbp]
\centering
\begin{tikzpicture}[x=1.3cm,y=1cm,
    endpoint/.style={rectangle,rounded corners=1.5pt,minimum size=18pt,
      draw=swapink,fill=white,line width=.7pt,inner sep=0pt},
    rowlabel/.style={font=\small,anchor=east,text=swapink}]
  \node[rowlabel] at (.48,.82) {level $r$};
  \node[rowlabel] at (.48,0) {letter $\beta_r$};
  \node[rowlabel] at (.48,-1.64) {index $i$};
  \foreach \r in {1,...,9}
    \node[font=\small] at (\r,.82) {$\r$};
  \foreach \r in {2,4,7,9}
    \draw[black!45,densely dotted] (\r,-.32)--(\r,-1.30);
  \draw[black!45,densely dashed] (2.5,.48)--(2.5,-.49);
  \node[text=black!55] at (1,0) {$2$};
  \node[endpoint,draw=swaprust,fill=swaprust!6] at (2,0) {$1$};
  \foreach \r/\b in {3/3,5/4,6/3,8/3}
    \node at (\r,0) {$\b$};
  \foreach \r in {4,7,9}
    \node[swap site,swap accent] at (\r,0) {$2$};
  \node[endpoint,draw=swaprust,fill=swaprust!6] (zero) at (2,-1.64) {$0$};
  \node[swap site] (one) at (4,-1.64) {$1$};
  \node[swap site,swap accent] (two) at (7,-1.64) {$2$};
  \node[endpoint,swap accent] (three) at (9,-1.64) {$3$};
  \draw[swap arrow] (one)--node[swap weight,above] {$\eta$} (zero);
  \draw[swap arrow] (one.east) to[bend left=21] node[swap weight,above=1pt] {$\theta$} (two.west);
  \draw[swap arrow] (two.west) to[bend left=21] node[swap weight,below=1pt] {$\eta$} (one.east);
  \draw[swap arrow] (two)--node[swap weight,above] {$\theta$} (three);
  \foreach \r/\txt in {2/failure,7/start,9/return}
    \node[font=\small] at (\r,-2.32) {\txt};
\end{tikzpicture}
\caption{From the background to the walk $Y$ in \cref{ex:embedded}.
The dotted lines match marker levels to indices. Forced passages through
$3$ and $4$ disappear. Reaching the $1$ at level $2$ lowers the carrier
and rules out a diagonal return.}
\label{fig:embedded}
\end{figure}

\begin{example}\label[example]{ex:embedded}
Take $u=2132432322$, $a=2$, and $0<\mu_2<1$. Deleting the last $2$ gives the background $213243232$. The $1$ at level $\delta=2$ cuts off the first $2$, leaving decision levels $y_1=4$, $y_2=7$, and $y_3=9$. As shown in \cref{fig:embedded}, a left step from level $9$ takes the marker to level $8$, where the $3$ forces it on to level $7$. Thus, after the initial left step and the forced passage, the walk $Y$ starts at index $2$. Here $h_2(u)=4$ and $\kappa=3$.
\end{example}

We still need to solve the gambler's-ruin problem for $Y$, and we want a formula that is valid on the entire segment $\{\eta,\theta\geq0,\ \eta+\theta=1\}$, including the endpoints and the point $\eta=\theta$. To this end, we define
\begin{equation}\label{eq:H}
K_\ell(\eta,\theta)=\sum_{i=0}^{\ell}\eta^{i}\theta^{\ell-i}
=\begin{cases}
\dfrac{\theta^{\ell+1}-\eta^{\ell+1}}{\theta-\eta},&\eta\neq\theta,\\[0.9em]
(\ell+1)\theta^{\ell},&\eta=\theta,
\end{cases}
\end{equation}
for $\ell\geq0$, and we set $K_{-1}=0$. When $\eta+\theta=1$, we have $K_0=K_1=1$ and
\begin{equation}\label{eq:H-recursion}
K_\ell=K_{\ell-1}-\eta\theta K_{\ell-2}\qquad(\ell\geq1)
\end{equation}
because $(\eta+\theta)K_{\ell-1}=K_\ell+\eta\theta K_{\ell-2}$. Each $K_\ell$ with $\ell\geq0$ is strictly positive on the segment since $K_\ell\geq\max\{\eta,\theta\}^\ell\geq2^{-\ell}$.

\begin{lemma}\label[lemma]{lem:gambler}
Let $\eta,\theta\geq0$ with $\eta+\theta=1$.
\begin{enumerate}[\normalfont(i)]
\item For $\kappa\geq1$, let $Y$ be the walk on $\{0,\ldots,\kappa\}$ with absorbing states $0$ and $\kappa$ that moves left with probability $\eta$ and right with probability $\theta$ from each interior state (when $\kappa=1$, both states are absorbing). Let $\tau_b=\inf\{r\geq0:Y_r=b\}$. Then
\begin{equation}\label{eq:gambler-solution}
\PP^Y_i(\tau_\kappa<\tau_0)=
\begin{cases}
0,&i=0,\\
\displaystyle\theta^{\kappa-i}\frac{K_{i-1}}{K_{\kappa-1}},
   &1\leq i\leq\kappa-1,\\[0.5em]
1,&i=\kappa.
\end{cases}
\end{equation}
\item For every $\ell\geq0$, we have
\begin{equation}\label{eq:F-K}
F_\ell(\eta\theta)=\eta\theta\,\frac{K_{\ell-1}}{K_\ell}.
\end{equation}
\end{enumerate}
\end{lemma}

\begin{proof}
(i) Let $g_i$ denote the right-hand side of \eqref{eq:gambler-solution}. Then $g_0=0$ and $g_\kappa=1$. For $0<i<\kappa$, the recursion \eqref{eq:H-recursion} gives
\[
\eta g_{i-1}+\theta g_{i+1}
=\theta^{\kappa-i}\,\frac{\eta\theta K_{i-2}+K_i}{K_{\kappa-1}}
=\theta^{\kappa-i}\,\frac{K_{i-1}}{K_{\kappa-1}}=g_i.
\]
Hence, $g(Y_r)$, stopped at the absorption time $\tau=\min\{\tau_0,\tau_\kappa\}$, is a bounded martingale. The walk is absorbed almost surely because, from every state, it reaches $\{0,\kappa\}$ within $\kappa$ steps with probability at least $\max\{\eta,\theta\}^\kappa\geq2^{-\kappa}$, and the Markov property allows us to iterate this bound. Therefore, the optional stopping theorem gives $g_i=\EE^Y_i[g(Y_\tau)]=\PP^Y_i(\tau_\kappa<\tau_0)$.

(ii) Let $t=\eta\theta$. The identity holds when $\ell=0$. If $F_{\ell-1}(t)=tK_{\ell-2}/K_{\ell-1}$ for some $\ell\geq1$, then it follows from \eqref{eq:H-recursion} that
\[
F_\ell(t)=\frac{t}{1-F_{\ell-1}(t)}
=\frac{tK_{\ell-1}}{K_{\ell-1}-tK_{\ell-2}}
=\frac{tK_{\ell-1}}{K_\ell}. \qedhere
\]
\end{proof}

When $\eta,\theta>0$ and $\eta\neq\theta$, the right-hand side of \eqref{eq:gambler-solution} is the classical expression $(1-(\eta/\theta)^i)/(1-(\eta/\theta)^\kappa)$; when $\eta=\theta=1/2$, it is equal to $i/\kappa$. Note that the form \eqref{eq:gambler-solution} has no apparent singularity at $\eta=\theta$ and remains valid at the endpoints.

\begin{proposition}\label[proposition]{prop:diagonal}
For every word $w$ with terminal pair $aa$ and active subword $u$, we have
\begin{equation}\label{eq:diagonal-identified}
(\X_k)_{w,w}=F_{h_a(u)-2}(\alpha_a)=d_k(w).
\end{equation}
\end{proposition}

\begin{proof}
If $\kappa=1$, then both sides vanish by \cref{lem:embedded}(iv) and the fact that $F_0=0$. If $\kappa\geq2$, then \cref{lem:embedded}(iv) and \cref{lem:gambler} give
\begin{equation}\label{eq:diagonal-value}
(\X_k)_{w,w}=\eta\,\PP^Y_{\kappa-1}(\tau_\kappa<\tau_0)
=\eta\theta\,\frac{K_{\kappa-2}}{K_{\kappa-1}}
=F_{\kappa-1}(\eta\theta).
\end{equation}
Since $\eta\theta=\alpha_a$ and $\kappa-1=h_a(u)-2$ by \eqref{eq:kappa}, this is \eqref{eq:diagonal-identified}.
\end{proof}

\subsection{Proof of \texorpdfstring{\cref{thm:spectrum}}{the Spectral Theorem}}\label{subsec:proof-spectrum}

\begin{proof}[Proof of \cref{thm:spectrum}]
In the original indexing, the terminal pair of a word $v$ is $(v_{j+k},v_{j+k+1})$. The entries of $\X_k$ are first-return probabilities, so $\mathbf Q_k\geq0$; the two implications in \eqref{eq:zero-target} are parts (ii) and (i) of \cref{lem:no-cycles}. We derived the relations $\mathbf Q_k\D_k=\mathbf Q_k^2=0$ and the triangular form \eqref{eq:triangular} from that lemma in \cref{subsec:zero-row}. By \cref{lem:no-cycles}(iii), the diagonal entry at a word with an unequal terminal pair is $0$, and by \cref{prop:diagonal}, the diagonal entry at a word with terminal pair $aa$ is $d_k(w)$. This shows that $\D_k=\diag(d_k(w))$ and proves \eqref{eq:DR}. Restricting the triangular form \eqref{eq:triangular} to $V_M$ yields \eqref{eq:charpoly}, and hence the statements about the eigenvalues of $\X_k|_{V_M}$ and $\A_k|_{V_M}=\Id-\X_k|_{V_M}$.

Now fix a composition $M$; we will prove \eqref{eq:composition-rho}. The diagonal entries of $\X_k$ are nonnegative, so it follows from \eqref{eq:charpoly} that $\rho(\X_k|_{V_M})$ is the largest of the numbers $d_k(w)$ for $w\in\Om_M$. Suppose $w\in\Om_M$ has terminal pair $aa$, and let $u$ be its active subword. Since $u$ has $k+2$ letters and at most $M_a$ of them are equal to $a$, we have $h_a(u)-2\leq\min\{k,M_a-2\}$. \Cref{lem:F} says that $F_\ell$ is nondecreasing in $\ell$, so $d_k(w)$ is at most the term indexed by $a$ on the right-hand side of \eqref{eq:composition-rho}. To see that this term is attained when $M_a\geq2$, consider a word in $\Om_M$ whose active block ends with $\min\{M_a,k+2\}$ copies of $a$ (such a word exists because $n\geq k+2$). This word has $h_a(u)=\min\{M_a,k+2\}$. When $M_a\leq1$, the term indexed by $a$ is $F_0(\alpha_a)=0$. If no species occurs twice, then every terminal pair is unequal and all diagonal entries vanish. This proves \eqref{eq:composition-rho}.

Now consider the full space $V$. If the active subword of a word consists entirely of copies of $a$, then $h_a(u)=k+2$, so the corresponding diagonal entry is $F_k(\alpha_a)$. Monotonicity in the index shows that no diagonal entry is larger than $\max_aF_k(\alpha_a)$, and \eqref{eq:F-bounds} then gives \eqref{eq:full-rho}. Because $k\geq1$, \cref{lem:F} tells us that $F_k$ is strictly increasing. Therefore, equality holds in \eqref{eq:full-rho} if and only if $\alpha_a=1/4$ (i.e., $\mu_a=1/2$) for some species $a$.
\end{proof}

\section{Sharp Norm Bounds and Their Consequences}\label{sec:bounds}

We continue to use the setup from \cref{sec:spectrum}. Thus, $(j,k)$ is an admissible block, $m=k+1$, the active block occupies positions $1,\ldots,m+1$ after relabeling, and $(w_m,w_{m+1})$ is the terminal pair of $w$. All identities and upper bounds below hold both on $V$ and on each composition sector $V_M$; sharpness will be shown on $V$ or on specific sectors.

\subsection{An Exact Inverse Formula}\label{subsec:inverse}

For each word $w$, we write
\[
d_w=(\D_k)_{w,w}=d_k(w),\qquad \sigma_w=(\X_k\one)_w.
\]
In other words, $d_w$ and $\sigma_w$ are the diagonal entry and the row sum of $\X_k$ in the row indexed by $w$. It follows from \eqref{eq:first-return-def} that $\sigma_w$ is the probability that the chain, started at $(m,w)$, returns to level $m$ before it is killed.

\begin{lemma}\label[lemma]{lem:inverse}
We have
\begin{equation}\label{eq:powers}
\X_k^s=\D_k^{s-1}\X_k\quad(s\geq1),\qquad
\A_k^{-1}=(\Id-\D_k)^{-1}(\Id+\mathbf Q_k).
\end{equation}
Moreover, $\X_k^s$ and $\A_k^{-1}$ are entrywise nonnegative, and
\begin{equation}\label{eq:inverse-row}
(\X_k^s\one)_w=d_w^{s-1}\sigma_w\quad(s\geq1),\qquad
(\A_k^{-1}\one)_w=1+\frac{\sigma_w}{1-d_w}.
\end{equation}
Consequently, $\norminf{\X_k^s}$ (respectively, $\norminf{\A_k^{-1}}$) is the maximum of the first (respectively, second) expression in \eqref{eq:inverse-row}, where the maximum is over $w\in\Om$ when working on $V$ and over $w\in\Om_M$ when working on $V_M$.
\end{lemma}

\begin{proof}
We know from \cref{thm:spectrum} that $\mathbf Q_k\D_k=\mathbf Q_k^2=0$, so $\X_k^2=(\D_k+\mathbf Q_k)^2=\D_k^2+\D_k\mathbf Q_k=\D_k\X_k$; the first identity now follows by induction on $s$. By \eqref{eq:F-bounds}, each $d_w$ satisfies $0\leq d_w<1/2$, so the diagonal matrix $\Id-\D_k$ is invertible. Since $(\Id-\D_k)^{-1}=\Id+\D_k(\Id-\D_k)^{-1}$ and $\mathbf Q_k\D_k=0$, we have $\mathbf Q_k(\Id-\D_k)^{-1}=\mathbf Q_k$. Hence,
\[
(\Id-\X_k)(\Id-\D_k)^{-1}(\Id+\mathbf Q_k)
=(\Id-\mathbf Q_k)(\Id+\mathbf Q_k)=\Id-\mathbf Q_k^2=\Id,
\]
proving the second identity. The nonnegativity claims are immediate from \eqref{eq:powers} because $\D_k,\mathbf Q_k\geq0$ and $d_w<1$. Finally, $\D_k$ is diagonal and $(\mathbf Q_k\one)_w=\sigma_w-d_w$, so the row sums of $\D_k^{s-1}\X_k$ and $(\Id-\D_k)^{-1}(\Id+\mathbf Q_k)$ at $w$ are $d_w^{s-1}\sigma_w$ and $(1+\sigma_w-d_w)/(1-d_w)$, respectively. For a nonnegative matrix, the norm $\norminf{\cdot}$ is the largest row sum.
\end{proof}

\subsection{Proof of the Row-Norm and Power Bounds}\label{subsec:norm-proof}

\begin{proof}[Proof of the inequalities in \cref{thm:norms}]
By \cref{lem:inverse}, it suffices to bound the row sums in \eqref{eq:inverse-row}. Since $\sigma_w$ is a probability, we have $\sigma_w\leq1$, so $\norminf{\X_k}\leq1$. If the terminal pair of $w$ is unequal, then $d_w=0$ by \cref{thm:spectrum}, so the second row sum in \eqref{eq:inverse-row} is $1+\sigma_w\leq2$. If the terminal pair is $aa$, then every return begins with a left step, which has probability $\mu_a$, and $d_w=F_{h_a(u)-2}(\mu_a\lambda_a)$. Therefore,
\begin{equation}\label{eq:row-control}
\sigma_w\leq\mu_a,\qquad
d_w\leq\lambda_a=1-\mu_a,
\end{equation}
where the second inequality follows from \eqref{eq:F-min}. Thus, $\sigma_w\leq1-d_w$, so the row sum is again at most $2$. This proves \eqref{eq:norms}; note that the argument includes the endpoints $\mu_a\in\{0,1\}$.

Now let $s\geq2$. At a word with an unequal terminal pair, the row sum $d_w^{s-1}\sigma_w$ of $\X_k^s$ vanishes because $d_w=0$. At a word with terminal pair $aa$, \eqref{eq:row-control} gives $d_w\sigma_w\leq\mu_a\lambda_a\leq\tfrac14$. Moreover, $d_w\leq b_k$ by \eqref{eq:F-bounds} and the monotonicity of $F_\ell$ in its index (since the index $h_a(u)-2$ is at most $k$). Hence,
\[
(\X_k^s\one)_w=d_w^{s-2}\,d_w\sigma_w
\leq\tfrac14 b_k^{s-2}\leq2^{-s},
\]
where the last inequality holds because $b_k<1/2$. This proves \eqref{eq:powers-bound}.

On a monochromatic sector with $M_a=n$, the space $V_M$ is $1$-dimensional, and the active subword of its only word consists entirely of copies of $a$. By \cref{thm:spectrum}, $\X_k$ is then the scalar $F_k(\alpha_a)$, and $\A_k^{-1}$ is the scalar $(1-F_k(\alpha_a))^{-1}$. Hence, the estimates \eqref{eq:one-species-norms} follow from \eqref{eq:F-bounds}. Since $k\geq1$, the function $F_k$ is strictly increasing by \cref{lem:F}, so equality holds in either estimate if and only if $\alpha_a=1/4$ (i.e., $\mu_a=1/2$).
\end{proof}

\subsection{Sharpness}\label{subsec:sharpness}

\begin{proof}[Proof of the sharpness assertions in \cref{thm:norms}]
To prove that the bounds on $V$ in \eqref{eq:norms} are sharp, it suffices to exhibit a word $w$ with $\sigma_w=1$ and $d_w=0$. Indeed, the row sums at such a word give $\norminf{\X_k}\geq1$ and (by \eqref{eq:inverse-row}) $\norminf{\A_k^{-1}}\geq2$.

Suppose $N\geq2$ and $\mu_1=0$, and let $a=1$ and $b=2$. Choose a word whose last three active letters are $aba$. Starting at the terminal level $m=k+1$, the chain follows the two-step path
\begin{equation}\label{eq:sharp-path}
(m,\ldots aba)\longrightarrow(m-1,\ldots aab)
\longrightarrow(m,\ldots aab).
\end{equation}
The first step is forced because $b>a$, and the second step has probability $\lambda_a=1$. Thus, $\sigma_w=1$. Moreover, $d_w=0$ because the terminal pair $ba$ is unequal. Note that the letters before the displayed triple are arbitrary.

Now suppose $N\geq3$. Choose a word whose last three active letters are $132$. Both steps in the path
\[
(m,\ldots132)\longrightarrow(m-1,\ldots123)\longrightarrow(m,\ldots213)
\]
are forced, so $\sigma_w=1$ and $d_w=0$ for every parameter vector.

Finally, on the monochromatic sector $M_a=n$ with $\mu_a=1/2$, we have
\begin{equation}\label{eq:mono-sharp}
\X_k=\frac{k}{2(k+1)},\qquad
\A_k^{-1}=\frac{2(k+1)}{k+2},
\end{equation}
which attains the bounds in \eqref{eq:one-species-norms} and the spectral bound \eqref{eq:full-rho}. This inverse norm approaches $2$ as $k\to\infty$; however, for fixed $k$, attaining $2$ requires at least two species.
\end{proof}

\begin{remark}\label[remark]{rem:rho-norm}
Let $n=N=3$, $M=(1,1,1)$, and $k=1$. On this sector, no word has an equal terminal pair, so $\D_1=0$. The forced return $132\to123\to213$ from the preceding proof gives
\[
\X_1^2=0,\qquad \rho(\X_1)=0,\qquad
\norminf{\X_1}=1,\qquad \norminf{\A_1^{-1}}=2.
\]
Thus, a nonzero return operator can have spectral radius $0$ and row norm $1$. In particular, this operator is nilpotent and is not diagonalizable.
\end{remark}

\subsection{Nilpotent Regimes and Stable Inversion}\label{subsec:consequences}

\begin{corollary}\label[corollary]{cor:nilpotent}
Let $M$ be a composition in which every species occurs at most twice. Then $\X_k^2=0$ on $V_M$ for every admissible block and every parameter vector. The same conclusion holds on $V$ when $\mu_a\in\{0,1\}$ for every species $a$. In either case, we have
\begin{equation}\label{eq:nilpotent-inverse}
\A_k^{-1}=\Id+\X_k.
\end{equation}
\end{corollary}

\begin{proof}
In the first case, the index of every $F$ in \eqref{eq:d} is $0$. In the second case, every $\alpha_a$ is $0$. Thus, $\D_k=0$ in either case, so \eqref{eq:powers} gives $\X_k^2=\D_k\X_k=0$ and $\A_k^{-1}=\Id+\mathbf Q_k=\Id+\X_k$.
\end{proof}

The case of binary parameters recovers \cite[Corollary~3.5]{LeeJSTAT2026}. The multiplicity condition also allows repeated species with arbitrary parameters. In this case, the spectrum is still $\{0\}$, although the matrix can be nonzero.

\begin{corollary}\label[corollary]{cor:truncation}
For every integer $r\geq1$, we have
\begin{equation}\label{eq:tail}
\left\lVert\A_k^{-1}-\sum_{s=0}^r\X_k^s\right\rVert_\infty
\leq\frac{b_k^{r-1}}{4(1-b_k)}\leq2^{-r}.
\end{equation}
Moreover, $\norminf{\A_k}\leq2$ and $\norminf{\A_k}\norminf{\A_k^{-1}}\leq4$.
\end{corollary}

\begin{proof}
By \eqref{eq:powers-bound}, the Neumann series $\A_k^{-1}=\sum_{s\geq0}\X_k^s$ converges in norm, and its tail after the term $s=r$ has norm at most $\sum_{s\geq r+1}\tfrac14b_k^{s-2}=b_k^{r-1}/(4(1-b_k))$. The last inequality in \eqref{eq:tail} follows from the fact that $b_k<1/2$. Finally, $\norminf{\A_k}=\norminf{\Id-\X_k}\leq1+\norminf{\X_k}\leq2$, which, together with \eqref{eq:norms}, gives the bound on the condition number.
\end{proof}

Both bounds are sharp on $V$ when $N\geq3$ or when $N=2$ and $\mu_1=0$. Indeed, \cref{subsec:sharpness} gives a word $w$ with $\sigma_w=1$ and $d_w=0$. The corresponding row of $\A_k$ has absolute row sum $2$, and the same row of $\A_k^{-1}$ has sum $2$ by \eqref{eq:inverse-row}.

These estimates control each recursive pivot uniformly in the number of species and the number of particles. However, they do not bound the full Green matrix $\T_m^{-1}$ uniformly in these quantities, and they do not control the accumulated error of a complete elimination without further analysis.

\section{Concluding Remarks}\label{sec:conclusion}

We have proven unique many-particle reduction for every finite species composition and every vector of interpolation parameters in the closed cube $[0,1]^N$, thereby resolving the general invertibility problem from \cite{LeeJSTAT2026}. Combined with the scattering relations and the reduction principle established in that article, this proves integrability via the coordinate Bethe ansatz throughout the cube. Our proof expressed the collision equations as a harmonic boundary-value problem for a finite killed Markov chain, and we deduced absorption from a routing argument based on the carrier. Identifying $\X_k$ as a terminal first-return kernel then revealed its triangular structure and reduced the computation of its diagonal entries to a one-dimensional hitting problem. This allowed us to determine the complete spectra (with algebraic multiplicities) of $\X_k$ and of the complementary pivots $\A_k=\Id-\X_k$ and to obtain the sharp uniform bounds $\norminf{\X_k}\leq1$ and $\norminf{\A_k^{-1}}\leq2$.

\section*{Acknowledgments}
Colin Defant and Eunghyun Lee thank the American Institute of Mathematics for hosting the June 2026 workshop where their collaboration on this problem began. Eunghyun Lee was supported by Nazarbayev University under the Faculty Development Competitive Research Grants Program for 2024--2026 (Grant No.~201223FD8822).

\smallskip
\noindent\textit{Use of AI tools.} In preparing this manuscript, Haobo Ma and Wenlin Zhang used AI tools (ChatGPT Pro, Codex, and Claude) for literature search, computation, and checking. Colin Defant and Eunghyun Lee used ChatGPT Astra for manuscript preparation, revision, and mathematical verification. All proofs can be checked by hand. The authors take full responsibility for the content.

\small
\bibliographystyle{plain}
\bibliography{swap_refs}

\end{document}